\documentclass[11pt]{article}
\usepackage[letterpaper,margin=1.05in]{geometry}
\usepackage{amsmath,amssymb,amsthm,mathtools}
\usepackage{booktabs,array}
\usepackage[T1]{fontenc}
\usepackage{lmodern}
\usepackage{microtype}
\usepackage{xcolor}
\usepackage[colorlinks=true,linkcolor=blue!55!black,citecolor=blue!55!black,urlcolor=blue!55!black]{hyperref}
\hypersetup{pdftitle={Anderson--Weber is not asymptotically optimal for symmetric rendezvous on complete graphs},pdfauthor={Donglei Du}}
\newtheorem{theorem}{Theorem}[section]
\newtheorem{proposition}[theorem]{Proposition}
\newtheorem{lemma}[theorem]{Lemma}
\newtheorem{corollary}[theorem]{Corollary}
\theoremstyle{definition}

\newcommand{\R}{\mathbb R}
\newcommand{\E}{\mathbb E}
\newcommand{\Prb}{\mathbb P}
\newcommand{\one}{\mathbf 1}
\newcommand{\PiFour}{\mathcal P}
\newcommand{\Lvs}{\mathcal L}
\newcommand{\diag}{\operatorname{diag}}
\title{Anderson--Weber is not asymptotically optimal for symmetric rendezvous on complete graphs}
\author{Donglei Du\\[3pt]
\small Faculty of Management, University of New Brunswick\\
\small Fredericton, NB E3B 5A3, Canada\\
\small \href{mailto:ddu@unb.ca}{ddu@unb.ca}\quad ORCID: \href{https://orcid.org/0000-0003-0111-8572}{0000-0003-0111-8572}}
\date{}
\begin{document}
\maketitle
\begin{abstract}
We disprove asymptotic Anderson--Weber optimality for symmetric rendezvous
on complete graphs. Let $M_n$ be the infimum expected first meeting day
among $n$ locations. An explicit rational law on nine partial-tour schedules
gives an analytic counterexample. A larger finite strategy and an
unrestricted computer-assisted lower certificate give
$0.811543515639636\leq\liminf M_n/n\leq\limsup M_n/n
\leq0.828459808205238$.
Anderson--Weber remains asymptotically optimal among synchronized complete
waiting or touring blocks with arbitrary temporal correlations. For the
four-location Mozart Caf\'e problem we prove
$3.520020047429838\leq M_4<3.562127632558436$.
The lower proof stops at shared initial segments of the private histories
and uses one affine inequality to justify continuation bounds; the upper
bound is an explicit rational renewal law. We also prove
certificate preservation when finite history trees are extended, quantitative finite
approximation, strict monotonicity under divisibility, and short-horizon
monotonicity. All strategy costs and finite certificates are specified for
verification with exact or outward-rounded arithmetic.
\end{abstract}
\noindent\textbf{Keywords:} symmetric rendezvous; complete graphs; partial tours;
continuation bounds; semidefinite certificates.
\tableofcontents

\section{Introduction and model}\label{sec:introduction}
Fix an integer $n\geq2$. Two players visit one of $n$ locations on each day.
The complete graph on these locations is denoted by $K_n$. They can distinguish
locations in their own private labelings, but have no common labeling,
communication or shared randomization. A meeting occurs when their visits
coincide. A \emph{symmetric strategy} is a common probability law on infinite
private visit sequences, from which the players sample independently. Write $[n]=\{1,\ldots,n\}$. The
relative labeling is an independent uniform permutation of $[n]$. This formulation
includes arbitrary private memory and choices depending on earlier failures:
sample each player's choices along the hypothetical execution in which every
visit fails. The hypothetical and actual executions agree until meeting.

Let $\tau\geq1$ be the first meeting day, and define
\[
 M_n=\inf\E\tau,
\]
where the infimum is over all symmetric strategies. If $R_n$ is the infimum
of the additional time conditional on distinct first locations, then
$M_n=1+(1-1/n)R_n$. These game values are defined as infima; our bounds
need no attainment assumption. Time in asymptotic statements is divided by $n$.

Anderson and Weber \cite{AW1990} proposed choosing independently, in blocks
of $n-1$ visits, between waiting at the initial location and touring the
remaining locations in random order. The strategy is optimal for two
locations, and Weber \cite{Weber2012} proved its optimality for three.
Weber \cite{Weber2009} improved it for four locations by correlating tours.
Cembrano, Fischer and Klimm \cite{CFK2026} gave an explicit improvement
for every finite $n\geq4$. Their finite-size improvement leaves open
Anderson and Weber's conjecture of asymptotic expected-time optimality.
The four-location instance is the Mozart Caf\'e problem
\cite{Alpern2013}; see \cite{Alpern1995,Alpern2002} for the general
rendezvous formulation and its history.

The optimized Anderson--Weber asymptotic coefficient is
\begin{equation}\label{eq:awconst}
 c_{\rm AW}=\frac{e^{-1}+\sqrt{(1-e^{-1})(3-e^{-1})}}2
 =0.8288849738\ldots.
\end{equation}
Our first result is a short analytic counterexample: a rational law on
nine schedules has coefficient less than $0.8287700007147$. The schedules
use complete tours of private halves of the locations and one interrupted
tour. Their analysis records which halves have already been tested against
a waiting opponent. An ordering change that is neutral among the complete
tour schedules improves their interaction with the interrupted schedule.
This supplies an explicit mechanism for a leading-order improvement.

A larger finite strategy and an unrestricted lower certificate give
\begin{align}
 L_\infty&=0.811543515639636275397644040430,\notag\\
 U_\infty&=0.828459808205237729670730180473.
 \label{eq:best-asym-constants}
\end{align}
These are outward-rounded rational bounds.
\begin{theorem}[Asymptotic interval]\label{thm:asymptotic-main}
For unrestricted symmetric rendezvous,
\begin{equation}\label{eq:intro-asym}
 L_\infty\leq\liminf_{n\to\infty}\frac{M_n}{n}
 \leq\limsup_{n\to\infty}\frac{M_n}{n}
 \leq U_\infty<c_{\rm AW}.
\end{equation}
Among strategies whose synchronized blocks of $n-1$ visits each consist
entirely of waiting or of touring $n-1$ distinct locations, the asymptotic
infimum is $c_{\rm AW}$, even with
arbitrary temporal correlations. Thus this restriction incurs a loss of
order $n$.
\end{theorem}
The existence of the unrestricted normalized limit is not assumed.
The upper endpoint comes from a rational strategy with 32 private groups,
three waiting locations and a finite continuation determined by the player's
own past waiting and touring choices. The lower bound retains distinct-visit
information and the requirement that both players' histories are independent
samples from the same law. Uniform continuum estimates and averaging over independent samples from
one common law transfer the finite certificate to all strategies; no
memory or support restriction is imposed.

Dani, Hayes, Moore and Russell \cite{Dani2016} introduced the permanent
analysis of arbitrary private sequences, proved asymptotic optimality of
Anderson--Weber for the fixed-deadline objective through the first $n$
visits, and obtained an expected-time lower bound of $0.6389n-o(n)$.
Their fixed-deadline result concerns a different objective. We give the
survival estimate needed here with its proof, then retain additional
continuation and distinct-visit information. Bonamy et al.
\cite{Bonamy2023} established a uniform positive cost of the symmetry
requirement. The quadratic and semidefinite approach to finite rendezvous
has precedents in \cite{AW1990,Fan2009,Weber2012}; related quadratic
fractional methods appear in \cite{Han2008}.

For four locations we obtain the following exact interval.
\begin{theorem}[Four-location interval]\label{thm:main}
\begin{equation}\label{eq:main}
 \frac{16896096227663227}{4800000000000000}
 \leq M_4\leq
 \frac{12807463810438121}{3595453372691024}.
\end{equation}
In particular,
$3.520020047429838958\leq M_4<3.562127632558435892$.
\end{theorem}
The lower certificate uses a finite tree of private histories and averages
inequalities obtained by stopping at shared initial segments of the two histories.
One affine lemma validates the proposed continuation bounds, including a bound
used again in its own continuation inequality. An explicit rational strategy
that repeats a finite block with fresh private randomization after each failure
supplies the upper endpoint. We also prove preservation of certificates when
every allowed continuation is retained in an extended history tree, and a
quantitative approximation theorem using ordinary
truncated meeting times. These results do not assert convergence of a fixed
semidefinite relaxation. The exact value of $M_4$ remains open.

The remaining structural results compare different graph sizes: strict
monotonicity under divisibility and monotonicity of sufficiently short
truncated objectives. General consecutive-size monotonicity remains open.
All numerical endpoints are accompanied by rational data and deterministic
verification programs. The mathematical definitions, validity arguments and
acceptance inequalities appear in the paper; the companion files contain
the large finite arrays. The complete reproducibility archive is available
as release~v1.0.0 of the \emph{Mozart Cafe verification archive}
\cite{DuVerification}. After extraction, the computational bundle is
\path{anc/proof/}; unless otherwise specified, computational file paths
throughout the paper are relative to that directory.
Appendix~\ref{app:verification} specifies the data and the exact scope of
the computational verification.

\paragraph{Organization of the paper.}
The asymptotic analysis occupies Sections~\ref{sec:survival-tools}--\ref{sec:block}.
Section~\ref{sec:survival-tools} proves the uniform nonmeeting estimate used
throughout this analysis. Section~\ref{sec:counterexample} gives the explicit
nine-schedule counterexample to asymptotic Anderson--Weber optimality,
and Sections~\ref{sec:best-asym-upper} and~\ref{sec:best-asym-lower} establish
the certified upper and unrestricted lower endpoints, respectively.
Section~\ref{sec:block} explains the limitation of synchronized blocks
consisting entirely of waiting or a complete tour: Anderson--Weber remains
asymptotically optimal within this class even with arbitrary temporal
correlations. Section~\ref{sec:monotone} then compares games on different
numbers of locations.

The four-location analysis begins in Section~\ref{sec:model}, which develops
the private-history formulation and its exact permutation counts.
Section~\ref{sec:continuation} converts finite history trees and continuation
inequalities into universal lower certificates;
Section~\ref{sec:lowercert} applies them to prove the rational lower endpoint.
Section~\ref{sec:refinement-duality} shows that extending history trees
preserves existing certificates when every legal continuation is retained
and the continuation estimates stay fixed. Section~\ref{sec:upper} gives the rational
renewal strategy attaining the stated upper endpoint and compares it with
a previously studied correlated-tour family.
Section~\ref{sec:convergence} proves quantitative convergence through time
truncation and increasingly strong finite convex relaxations.

Section~\ref{sec:open-questions} collects the open questions, and
Appendix~\ref{app:verification} specifies the certificate data,
reconstruction procedures, and scope of the computational verification.
Readers interested primarily in the analytic refutation may focus on
Sections~\ref{sec:survival-tools} and~\ref{sec:counterexample}.
Readers interested in four locations may proceed directly from this
introduction to Section~\ref{sec:model}.

\section{A uniform survival estimate}\label{sec:survival-tools}
We first express the probability of no meeting through the distinct label
pairs tested by two private visit sequences. Uniformity in the sequences
lets the same estimate support both explicit constructions and unrestricted
lower bounds. We then derive a lower bound on the remaining cost and an
interval-ordering rule needed by the later lower-bound analysis. All error
estimates are uniform over schedules of the stated bounded length.

\begin{lemma}[Sparse forbidden pairs]\label{lem:sparse-permutation}
Let $Z_n\subseteq[n]\times[n]$, with $|Z_n|\leq Kn$ for a fixed $K$,
and suppose that each row and column contains at most $\kappa_n=o(n)$
pairs.  A uniform permutation $\pi$ avoids all these pairs with probability
\[
 \Prb\{(\pi(j),j)\notin Z_n\text{ for all }j\}
 =\exp(-|Z_n|/n)+o(1).
\]
The error is uniform over sets satisfying the given degree bound
$\kappa_n=o(n)$.
\end{lemma}
\begin{proof}
Let $N$ count the pairs hit by $\pi$, and write
$(N)_r=N(N-1)\cdots(N-r+1)$. For a fixed positive integer $r$,
an ordered $r$-tuple of pairs contributes to $\E(N)_r$ precisely when
its rows and columns are distinct.  The number of ordered tuples with a
conflict is at most $O_{K,r}(n^{r-1}(\kappa_n+1))$: choose a conflicting
pair of positions, its first pair, its second pair in the same row or
column, and then the remaining pairs.  Consequently
\[
 \E(N)_r=(|Z_n|/n)^r+o(1)
\]
uniformly.  The two Bonferroni bounds truncate the alternating factorial
moment expansion for $\Prb(N=0)$.  First let $n$ tend to infinity at
fixed truncation, and then increase the truncation.  The exponential
series converges uniformly for $|Z_n|/n\in[0,K]$, proving the assertion.
\end{proof}

Fix $K>0$.  Call a private label \emph{frequent} if it occurs more than
$n^{2/3}$ times in that player's first $\lceil Kn\rceil$ visits, and
\emph{rare} otherwise.  This classification is fixed at every shorter
prefix.  A visit to a frequent label is a \emph{waiting step}; a visit to
a rare label is a \emph{wandering step}.  These words describe the
classification, rather than an assumed form of strategy.

A pair of private labels is \emph{tested} when the players visit them on
the same day. For a fixed pair of schedules and a prefix, let $b_i$ be the
number of distinct rare labels of the second player tested while the first player
visits its $i$th frequent label.  Define $c_j$ with the players reversed.
Let $z$ count the distinct ordered rare--rare label pairs tested in the
prefix.  Define its \emph{distinct-test survival expression} by
\[
 D_n=\prod_i(1-b_i/n)\prod_j(1-c_j/n)e^{-z/n},
\]
with an empty product equal to one.

\begin{lemma}[Uniform distinct-test formula]\label{lem:distinct-survival}
For every prefix of length at most $\lceil Kn\rceil$,
\[
 \Prb(\text{no meeting in the prefix}\mid\text{the schedules})
 =D_n+o(1).
\]
\end{lemma}
\begin{proof}
Each schedule has $O_K(n^{1/3})$ frequent labels.  Expose the matches of
all frequent labels under the uniform relative permutation.  They can
be coupled to independent uniform choices of partners: the coupling
fails only if a chosen partner is frequent or two choices on the same
side coincide.  A union bound gives failure probability
$O_K(n^{-1/3})$.  Conditioned on no conflict these choices have exactly the permutation
exposure law conditional on no frequent--frequent match: every such
partial matching has the same number of completions. The latter excluded
event also has probability $O_K(n^{-1/3})$.  For the independent
choices, avoidance of all frequent--rare tests has probability
$\prod_i(1-b_i/n)\prod_j(1-c_j/n)$.

After these matches are exposed, the remaining bijection is uniform
on $m=n-O_K(n^{1/3})$ rare labels on either side.  Its forbidden pairs
have maximum row and column degree at most $n^{2/3}$.  If $z'$ is their
number, Lemma~\ref{lem:sparse-permutation} gives conditional avoidance
$e^{-z'/m}+o(1)$, uniformly over the exposure.  Only pairs incident to
removed rare labels are lost.  Their expected number is $O_K(n^{1/3})$,
since each of the at most $Kn+1$ tests has probability
$O_K(n^{-2/3})$ of using such a label.  Thus
\[
 \E\bigl|e^{-z'/m}-e^{-z/n}\bigr|=o(1).
\]
This estimate holds after multiplication by any avoidance indicator
bounded by one; no independence from the exposed mixed tests is needed.
Combining the estimates proves the formula.  Every bound used only $K$
and the frequency threshold, which proves the asserted uniformity.
\end{proof}

This is the bounded-horizon form of the permanent argument of
\cite[Lemmas 2--3 and Eq.~(4)]{Dani2016}; the proof is included to make
the fixed-classification and uniform-error requirements explicit.
For normalized time $t$, let $a,b,c,d$ be the numbers of steps of types
waiting/waiting, waiting/wandering, wandering/waiting and
wandering/wandering, divided by $n$.  Put $[u]_+=\max(u,0)$ and
\[
 F(a,b,c,d)=[1-b]_+[1-c]_+e^{-d}.
\]
Since $\sum_i b_i\leq nb$, $\sum_j c_j\leq nc$ and $z\leq nd$,
the product inequality $\prod_i(1-u_i)\geq[1-\sum_i u_i]_+$ gives:

\begin{corollary}[Uniform occupation bound]\label{lem:asympermanent}
Uniformly over the schedules and prefixes of a fixed bounded horizon,
the conditional survival probability is at least $F(a,b,c,d)-o(1)$.
\end{corollary}

Represent each schedule by the indicator of its wandering steps, viewed
as a step function of normalized time. The pair's four cumulative occupation
counts are absolutely continuous and have derivative one in exactly one
of the four modes almost everywhere. Along such a path write
$F(t)=F(a(t),b(t),c(t),d(t))$.  Integrating the uniform estimate changes the
normalized tail sum by $o(1)$. We may also allow the four derivatives to
be nonnegative and sum to one; this enlarges the set over which a lower
estimate is minimized.

\begin{lemma}[Free continuation]\label{lem:free-tail}\label{thm:asym-tail}
At any normalized time $t$, write
\[
 B=[1-b(t)]_+,\quad C=[1-c(t)]_+,\quad m=\min(B,C),
 \qquad G(t)=\tfrac12 BCm e^{-d(t)}.
\]
For every continuation of the four occupation counts,
\[
 \int_t^{t+1}F(s)\,ds\geq G(t).
\]
The bound is attained in the free occupation relaxation, which permits
the pair to choose the future modes jointly.  Moreover $F+G'\geq0$
almost everywhere along every occupation path.
\end{lemma}
\begin{proof}
The assertion is immediate if $m=0$.  During an additional time
$0\leq s\leq m$, let $u,v,w$ be the increments of $b,c,d$.  Their sum
is at most $s$.  Dividing survival by its initial value and using
$e^{-w}\geq1-w/m$ gives
\[
 \frac{F(t+s)}{F(t)}
 \geq(1-u/m)(1-v/m)(1-w/m)\geq1-s/m.
\]
Integration proves the bound.  Spending the next $m$ units entirely
in the asymmetric mode with smaller remaining budget attains it.
For the last assertion, assume $0<B\leq C$ and divide $F+G'$ by
$e^{-d}$.  In the four modes the resulting values are respectively
\[
 BC,\qquad 0,\qquad B(C-B/2),\qquad BC(1-B/2),
\]
where the second entry depletes $B$.  They are nonnegative.  Interchange
$B,C$ for the other ordering.  The potential is Lipschitz and the same
conclusion holds almost everywhere at ties and saturation.
\end{proof}

\begin{lemma}[Ordered interval cost]\label{lem:ordered-occupation}
Fix nonnegative increments of the four modes summing to the interval
length. Among occupation paths with nonnegative derivatives summing to one,
the least integral of $F$ is achieved by one of the orders $(b,c,d,a)$ or
$(c,b,d,a)$.  Write $B,C$ for its initial positive-part budgets,
$B',C'$ for its final budgets, $z=\Delta d$, and $w=\Delta a$.
With $I_B=(B^2-B'^2)/2$ and $I_C=(C^2-C'^2)/2$, the minimum is
\[
 e^{-d}\left\{\min(CI_B+B'I_C,BI_C+C'I_B)
       +B'C'(1-e^{-z}+we^{-z})\right\}.
\]
\end{lemma}
\begin{proof}
Waiting/waiting can be moved to the end because $F$ is nonincreasing.
Interchanging adjacent $b$ and $d$ runs of lengths $u,v$, respectively,
changes the cost of the order $b,d$ minus that of $d,b$ by
\[
 Ce^{-d}(1-e^{-v})\left\{\frac{B^2-(B-u)_+^2}{2}
                              -(B-(B-u)_+)\right\}\leq0.
\]
The same holds for $c,d$.  Thus joint wandering can follow both
asymmetric modes.  For an alternating portion $b^x c^v b^{u-x}$,
put $Z=(B-x)_+$, $Y=(B-u)_+$ and $D=(C-v)_+$.  Its cost, divided by
$e^{-d}$, is
\[
 C(B^2-Z^2)/2+Z(C^2-D^2)/2+D(Z^2-Y^2)/2.
\]
This is concave in $Z\in[Y,B]$, so an endpoint eliminates a run
without increasing cost.  Repetition leaves at most two asymmetric
runs.  Integration gives the displayed formula.  Finally, approximating
measurable controls by four runs with the same increments in each cell
preserves endpoints and converges uniformly in cumulative counts.
Continuity of $F$ extends the result to those controls.
\end{proof}

\section{An analytic counterexample using partial tours}\label{sec:counterexample}

An explicit rational distribution on nine schedules suffices to disprove
asymptotic Anderson--Weber optimality. The key distinction is between elapsed
touring time and the set of locations already tested against a waiting
opponent. A change in tour order improves interaction with an interrupted
tour, and a direct calculation certifies the strict improvement.

For $n\geq3$, let $m=\lfloor(n-1)/2\rfloor$. At the start of each period,
each player privately chooses a uniform home and a uniform ordered pair of
disjoint groups $A,B$, each containing $m$ non-home locations. If one location
remains, it is omitted.
A period has six intervals of $m$ visits. The symbol $W$ means waiting at
home; $A$ or $B$ means visiting the entire indicated group in a fresh
independent uniform order. Groups are fixed within a period. After failure,
both players resample everything independently. The first visit is the first
prescribed action, with no additional visit to home.

Set $p=49/200$ and $\varepsilon=3/250$. The eight ordinary schedules in
Table~\ref{tab:partial-schedules} arise by independently choosing three
block types, with waiting probability $p$, and then using the indicated
half-tour orders. The ordinary law has total mass $1-\varepsilon$; the
exceptional schedule $X=AW\mid WB\mid WA$ has mass $\varepsilon$.
The bars separate pairs of intervals and consume no time. Put $q=e^{-1/2}$.
For a pair of schedules $x,y$, let $C(x,y)$ be its limiting expected
time spent in a period divided by $n$, and $D(x,y)$ its limiting terminal
survival probability.

\begin{table}[htbp]
\centering
\caption{The complete rational strategy and its costs against $X$.
The ordinary schedule probability is $(1-\varepsilon)$ times the displayed
weight. Put $q=e^{-1/2}$.}\label{tab:partial-schedules}
\begin{tabular}{lccc}\toprule
Schedule $y$&Conditional weight&$C(X,y)$&$D(X,y)$\\\midrule
$WW\mid WW\mid WW$&$p^3$&$1$&$0$\\
$WW\mid WW\mid AB$&$p^2(1-p)$&$1$&$0$\\
$WW\mid AB\mid WW$&$p^2(1-p)$&$17/16$&$q/4$\\
$WW\mid AB\mid BA$&$p(1-p)^2$&$17/16-3q/16$&$0$\\
$AB\mid WW\mid WW$&$p^2(1-p)$&$1$&$0$\\
$AB\mid WW\mid AB$&$p(1-p)^2$&$1-q/8$&$0$\\
$AB\mid AB\mid WW$&$p(1-p)^2$&$1-q/2$&$0$\\
$AB\mid AB\mid AB$&$(1-p)^3$&$1-q/2$&$0$\\\midrule
$X=AW\mid WB\mid WA$&\text{mass }$\varepsilon$&
$1+q+q^2/2-q^3$&$q^3$\\\bottomrule
\end{tabular}
\end{table}

We evaluate these quantities without enumerating physical labelings.
At normalized time $t$, let $u(t)$ be the fraction of the first player's
locations already tested against the second player's waiting home. A
completed mixed half-tour contributes $1/2$ for its group; the first
partial mixed tour of that group contributes its elapsed normalized time.
Repeating a completed group adds nothing. Define $v(t)$ with players
reversed, and let $d(t)$ be the duration of simultaneous touring.
\begin{lemma}[Half-tour survival]\label{lem:half-kernel}
The limiting survival function is
\begin{equation}\label{eq:half-survival}
 S(t)=(1-u(t))(1-v(t))e^{-d(t)}.
\end{equation}
Consequently $C(x,y)=\int_0^3S(t)\,dt$ and $D(x,y)=S(3)$.
\end{lemma}
\begin{proof}
The homes coincide with probability $1/n$.
Each mixed half-tour tests a uniform subset against the opposite home, so
the two avoidance factors converge to $1-u$ and $1-v$. The tours visit
each label a bounded number of times. In simultaneous touring intervals,
the number of repeated ordered pairs of labels has bounded expectation:
conditional on the groups, a repeat for a player is impossible within one
scan and otherwise has probability at most $1/m$. Independent fresh orders
therefore bound a repeated ordered pair by $1/m^2$.
There are $O(n^2)$ pairs of times. Thus the number of distinct simultaneous
tour tests is $nd(t)+o(n)$ in probability. Lemma~\ref{lem:distinct-survival}
gives \eqref{eq:half-survival}, jointly with home avoidance. The omitted
location and exceptional home coincidences change survival by $o(1)$.
Bounded convergence on the period, whose normalized length tends to three,
gives the integral.
\end{proof}

For clarity, every table entry follows from one interval rule. Suppose the
uncovered fractions at its start are $u_0=1-u$, $v_0=1-v$, and $j$ simultaneous
half-tours have been completed. A joint tour contributes
$u_0v_0q^j(1-q)$ and increments $j$. A new mixed half-tour by the first
player contributes $v_0q^j(u_0/2-1/8)$ and reduces $u_0$ by $1/2$.
Interchange players for the other orientation. A joint wait or a repeated
mixed half-tour contributes $u_0v_0q^j/2$. The terminal survival is
$u_0v_0q^j$. These rules are just the integrals of
\eqref{eq:half-survival} over a half-unit interval.

For an ordinary pair, a complete block with different roles exhausts both
halves and hence ends with zero limiting survival. The ordinary-pair mean
costs therefore do not depend on the order of the halves. Put
\[
 a=p+(1-p)^2(1-q^2),\qquad b=p^2+(1-p)^2q^2.
\]
Then the ordinary-pair averages are $C_o=a(1+b+b^2)$ and $D_o=b^3$.
Averaging the first eight rows of the table at $p=49/200$ gives
\[
 C_m=\frac{25895960-8413569q}{25600000},\qquad
 D_m=\frac{362551q}{32000000}.
\]
Write $C_x=1+q+q^2/2-q^3$ and $D_x=q^3$. The full mixture has
\begin{align}\label{eq:partial-C-D}
 C&=(1-\varepsilon)^2C_o+2\varepsilon(1-\varepsilon)C_m+
       \varepsilon^2C_x,\notag\\
 D&=(1-\varepsilon)^2D_o+2\varepsilon(1-\varepsilon)D_m+
       \varepsilon^2D_x.
\end{align}

\begin{theorem}[Strict asymptotic improvement]\label{thm:refutation}
The nine-schedule strategy has limiting normalized meeting time
\begin{equation}\label{eq:new-upper}
 c_9=\frac{C}{1-D},\qquad
 0.8287700007145<c_9<0.8287700007147<c_{\rm AW}.
\end{equation}
\end{theorem}
\begin{proof}
For finite $n$, let $C_n$ be the expected time spent in a period and $D_n$
its survival probability. Conditional on any fixed relative labeling,
fresh homes, groups and orders give every period the same distribution,
independently of the past. This distribution is independent of the fixed
relative labeling by permutation symmetry. Thus the same period law holds
after every failure, and the renewal equation gives expected meeting day
$C_n/(1-D_n)$. Lemma~\ref{lem:half-kernel} gives
$C_n/n\to C$ and $D_n\to D<1$.

For an exact comparison, the alternating exponential series of orders
19 and 18 gives
\[
 \frac{6065306597126334}{10^{16}}<q<
 \frac{6065306597126335}{10^{16}}.
\]
Substitution into the polynomials \eqref{eq:partial-C-D}, rounding each
term according to its sign, and rational cross-multiplication give the two
bounds on $c_9$. To compare with \eqref{eq:awconst}, put
$r=82888497/10^8$. The same enclosure gives $2r>q^2$ and
$3-4r^2-4(1-r)q^2>0$, so squaring positive quantities gives
$c_{\rm AW}>r$. All comparisons reduce to these displayed rational
polynomials; \path{anc/verify_counterexample.py} also checks the table
and all 81 ordered schedule pairs.
\end{proof}

The mechanism is the distinction between elapsed tour time and distinct
coverage. Reversing the last tour in $WW\mid AB\mid BA$ leaves its
ordinary-pair costs unchanged, but lowers its cost against $X$. The table
and the rational mixture certify the resulting improvement. Its mechanism
is the information retained about which half has already been tested
against the waiting home.

\section{The certified asymptotic upper endpoint}\label{sec:best-asym-upper}
We give the finite strategy that yields the stated asymptotic upper bound.
Its analysis tracks the locations still possible for a waiting opponent and
the expected position at which a subsequent tour would visit them. A finite
recurrence evaluates the continuation, while rigorous numerical enclosures
turn the evaluation into a certified upper bound.

For $n\geq35$, each player privately chooses three distinct waiting locations and partitions
the others uniformly into $h=32$ groups whose sizes differ by at most one.
The player independently samples one of the 223 components in
\path{anc/asym_upper/best_law.json}, with probability proportional to its
positive integer weight. A component specifies a prefix of 192 slots,
each of length $\lceil(n-3)/h\rceil$. A slot either waits at a designated
waiting location or scans one group in a fresh uniform order, padding a
shorter scan by a repeated visit. Its limiting normalized duration is $1/h$.

After the prefix there are 63 epochs of $n$ visits. In each epoch a player
either waits at one of its waiting locations or tours all $n$ locations,
scanning groups in order $1,\ldots,h$ with fresh internal orders and then
visiting the three reserved locations. The waiting probability and chosen
location depend on the component and on the player's waiting/touring
choices in the first five epochs. At depth five these parameters are
reused, with independent coins, for the remaining 58 epochs. A mixed
waiting/touring epoch always meets, so survival implies that the players'
roles agreed. Each player can therefore infer this common role sequence
from its own choices. After the 63 epochs the players choose independent
uniform locations on every visit. All decisions use only private data and
the common clock.

We give a finite evaluation formula, including the conditional information
retained at the end of the prefix. Fix two components. For each waiting
location $a$ of the second player, let $L_a\subseteq[h]$ be the first
player's groups not yet scanned while the second waited there. Define
$R_a$ with players reversed. Initially all six sets are $[h]$. Let $d$
count completed joint-scan slots. The survival probability at a slot
boundary converges to
\begin{equation}\label{eq:best-upper-survival}
 U=e^{-d/h}\frac{\prod_{a=1}^3|L_a||R_a|}{h^6}.
\end{equation}
A mixed slot deletes its scanned group from the appropriate set. A
joint-scan slot increments $d$; its integrated survival is
$U(1-e^{-1/h})$, with $U$ evaluated at its start. Every other slot has
affine survival and contributes the mean of its endpoint values divided
by $h$. These rules define the prefix integral $P$.

The information needed by the continuation is $U$ together with the
survival-weighted mean normalized ranks of the opposite waiting locations in a fresh
complete tour. For the first player's tour define
\begin{equation}\label{eq:best-upper-ranks}
 A_a=e^{-d/h}
 \frac{\displaystyle\sum_{c\in L_a}(2c-1)
       \prod_{b\ne a}|L_b|\prod_b|R_b|}{2h^7},
\end{equation}
and define $B_a$ with players reversed. The formula remains valid when
some candidate set is empty.

\begin{lemma}[Finite evaluation]\label{lem:best-upper-kernel}
Equations \eqref{eq:best-upper-survival}--\eqref{eq:best-upper-ranks}
give the limiting prefix survival, integral and weighted ranks. Put
$z=e^{-1}$. Let $s$ be the common string of preceding epoch roles, with
$0$ for joint waiting and $1$ for joint touring. At this node let the two
waiting probabilities be $u,v$ and their chosen waiting locations be $a,b$.
If $C_s$ denotes
the remaining cost weighted by the \emph{original prefix} survival, then
\begin{align}\label{eq:best-upper-recursion}
 C_s={}&U\{uv+(1-z)(1-u)(1-v)\}
       +A_b(1-u)v+B_a u(1-v)\notag\\
      &+uvC_{s0}+z(1-u)(1-v)C_{s1}.
\end{align}
The children denote surviving joint waiting and joint touring. The terminal
value after all structured epochs is $U$.
\end{lemma}
\begin{proof}
The finitely many reserved locations of opposite players are distinct
except on an event of probability $O(1/n)$. Their groups in the opposite
partitions converge jointly to independent uniform group choices. Mixed
slots exclude exactly the scanned groups; within a first scan the avoidance
probability is affine. This gives the six candidate-set factors.

Every nonreserved label has bounded multiplicity in the fixed structured
horizon. As in Lemma~\ref{lem:half-kernel}, the expected number of repeated
ordered pairs in joint scans is $O(1)$. Lemma~\ref{lem:distinct-survival}
therefore gives the exponential factor, jointly with the reserved-location
tests. Exposing their finitely many matches removes only $O(1)$ sparse
pairs, since nonreserved label multiplicities are bounded. Residual avoidance
has the same limiting factor uniformly, so surviving joint tours do not
bias candidate-group probabilities or within-group ranks. Within a group $c$, the mean normalized rank in a fresh complete
tour tends to $(2c-1)/(2h)$. Averaging over its still possible groups gives
\eqref{eq:best-upper-ranks}.

In an epoch, joint waiting costs $U$ and preserves the information; joint
touring costs $U(1-z)$ and multiplies subsequent survival and weighted ranks
by $z$. A mixed epoch costs the appropriate $A_b$ or $B_a$ and then meets.
Conditioning on the four role pairs gives \eqref{eq:best-upper-recursion}.
Each child cost is computed with the original $U,A,B$; the displayed
multipliers account for the preceding surviving roles. At depth five the
same affine operation is iterated for the remaining epochs. Uniform
wandering has expected additional time exactly $n$, giving terminal value
$U$. No division by a candidate-set size or a renewal denominator is used.
\end{proof}

For component probabilities $p_i$, write $P_{ij}$ for the prefix integral
and $C_{ij}$ for the root continuation cost of component pair $i,j$.
The strategy's limiting coefficient is the finite expression
\begin{equation}\label{eq:best-upper-cost}
 c_U=\sum_{i,j=1}^{223}p_ip_j(P_{ij}+C_{ij}).
\end{equation}
\begin{theorem}[Certified asymptotic upper bound]\label{thm:best-asym-upper}
The specified rational strategy satisfies
\begin{equation}\label{eq:best-asym-upper}
 \begin{split}
 0.828459808205237729670730180472&\leq c_U\\
 &\leq0.828459808205237729670730180473.
 \end{split}
\end{equation}
In particular, $\limsup_{n\to\infty}M_n/n\leq U_\infty$.
\end{theorem}
\begin{proof}
The rational component weights and coin probabilities define the strategy.
The recurrence above evaluates its cost using only rational operations and
exponentials of rational numbers. Alternating Taylor bounds and directed
rational arithmetic enclose \eqref{eq:best-upper-cost} in
\eqref{eq:best-asym-upper}. Two independent evaluations reconstruct the
candidate sets and ranks, or their equivalent first-hit distributions,
respectively; Appendix~\ref{app:verification} specifies the data and checks.

The structured horizon is $69n+O(1)$, followed by a fallback of mean $n$.
Padding, unequal group sizes, reserved-location visits and exceptional
coincidences affect only $O(1)$ visits or events of probability $O(1/n)$.
Their normalized expected-time contribution is $o(1)$. Bounded convergence
on the structured horizon, together with its final survival probability
times the fallback mean, proves convergence to \eqref{eq:best-upper-cost}.
Taking the infimum over symmetric strategies proves the game bound.
\end{proof}

\section{An unrestricted asymptotic lower certificate}
\label{sec:best-asym-lower}
The lower bound must hold for every admissible strategy, including strategies
with arbitrarily long private memory. Starting from
Section~\ref{sec:survival-tools}, we retain the requirement that the players'
histories are independent samples from one common law and express part of
the resulting constraint through nonnegative quadratic forms. Continuation
estimates and additional costs caused by repeated visits supply further
lower bounds. The final step combines these inequalities into a finite
rational certificate; discretization verifies the inequalities uniformly
over the original strategies.

\begin{theorem}\label{thm:best-asym-lower}
For arbitrary symmetric strategies,
\[
 \liminf_{n\to\infty}\frac{M_n}{n}
 \geq L_\infty=0.811543515639636275397644040430.
\]
The decimal is rounded downward from the rational certificate.
\end{theorem}

\subsection{The occupation problem and its finite certificate}
Fix the frequent/rare classification on the first $\lceil10n\rceil$
visits.  A \emph{role history} is its wandering indicator
$X:[0,10]\to\{0,1\}$.  The two role histories are independent samples
from the original common strategy law.  For a pair $X,Y$, their four
occupation counts are the integrals of
$(1-X)(1-Y),(1-X)Y,X(1-Y),XY$.  Let
\[
 A(X,Y)=\int_0^3 F(t)\,dt+G(3),\qquad
 T(X,Y)=\int_3^{10}F(t)\,dt-G(3).
\]
Here $F$ and $G$ are the functions of Section~\ref{sec:survival-tools}.
Lemma~\ref{lem:free-tail} gives $T\geq0$ pairwise.  If $D_n(t)$ is the
distinct-test expression, then Lemma~\ref{lem:distinct-survival} gives,
uniformly over finite-game strategies,
\begin{equation}\label{eq:lower-physical-start}
 \frac{\E\tau}{n}\geq
 \E[A+T]+\E\int_0^3(D_n-F)\,dt-o(1).
\end{equation}
All estimates below hold for the finite step histories themselves.
Thus no existence of a limiting history law or of $\lim M_n/n$ is used.

For a single history put $s(t)=\int_0^tX(u)\,du$ and
$t_j=j/8$ for $0\leq j\leq24$.  For $1\leq j\leq24$, set
$x_j=s(t_j)/t_j$ and $r_j=8(s(t_j)-s(t_{j-1}))$.
Its \emph{terminal type} is
\[
 i(X)=\min\{768,\lfloor256s(3)\rfloor\}.
\]
The type cells are closed when taking lower minima:
$I_i=[i/256,\min(3,(i+1)/256)]$.  The actual random type still uses
the stated floor convention, so its probability vector
$p=(p_0,\ldots,p_{768})$ is a single, pair-independent law.
For any set $\mathcal B$ of types, write
$p(\mathcal B)=\sum_{i\in\mathcal B}p_i$, and let
$\boldsymbol1_{\mathcal B}$ be its indicator vector on the type set.
Write $\boldsymbol1$ for the all-ones vector on that set.

We use \emph{positive semidefinite kernels} of the form
\[K(X,Y)=\langle\Phi(X),\Phi(Y)\rangle\]
for bounded measurable feature maps $\Phi$ into separable real Hilbert
spaces. For independent histories with common law $\mu$,
\begin{equation}\label{eq:kernel-mean-square}
 \E K(X,Y)=\|\E\Phi(X)\|^2\geq0.
\end{equation}
This expectation is taken before conditioning on nonmeeting.

\subsection{The kernel and the two recurrences}
Let $\ell_1,\ldots,\ell_7$ be the quadratic B-spline basis on the knot
sequence
\[
 0,0,0,1/5,2/5,3/5,4/5,1,1,1.
\]
Denote these knots by $\xi_i$. Precisely, the degree-zero functions are indicators of the half-open
knot intervals, the higher degrees are defined by the Cox--de Boor
recursion
\[
 B_{i,k}(x)=\frac{x-\xi_i}{\xi_{i+k}-\xi_i}B_{i,k-1}(x)
  +\frac{\xi_{i+k+1}-x}{\xi_{i+k+1}-\xi_{i+1}}B_{i+1,k-1}(x),
\]
with zero terms for zero denominators, and the endpoint values are
the continuous limits.  Write $\ell(x)=(\ell_1(x),\ldots,\ell_7(x))$ and put
$f(x,r)=(\ell(x),(2r-1)\ell(x))\in\R^{14}$.
For the six pairs
\[
 (u,v)=(0,0),(1,0),(2,0),(0,1),(1,1),(0,2),
\]
let $R_{j,u,v}$ be the integer $14$-by-$14$ factor in the certificate,
divided by $10^7$.  Define
\[
 \kappa_j=4\left(t_j^{-1}\int_0^{t_j}XY-x_j(X)x_j(Y)\right),\qquad
 \lambda_j=4\left(8\int_{t_{j-1}}^{t_j}XY-r_j(X)r_j(Y)\right),
\]
and
\begin{equation}\label{eq:explicit-trajectory-kernel}
 K(X,Y)=\sum_{j=1}^{24}\sum_{u+v\leq2}
 \langle f_j(X)R_{j,u,v},f_j(Y)R_{j,u,v}\rangle
                  \kappa_j^u\lambda_j^v.
\end{equation}
The notation $\sum_{u+v\leq2}$ refers to the six listed pairs, and
$f_j=f(x_j,r_j)$.  Centered indicators show that $\kappa_j$ and
$\lambda_j$ are inner-product kernels.  Tensor products therefore
prove positivity of every summand in \eqref{eq:explicit-trajectory-kernel}.

All sums over $(j,u)$ below use $1\leq j\leq24$ and $0\leq u\leq2$.
For $v=0$, projection of the cumulative centered indicator onto the
contrast between the last interval and its preceding prefix gives
\[
 g_{j,u}(X)=(r_j-x_j)^u f_j(X)R_{j,u,0},\qquad
 w_{j,u}=\left(\frac4{j-1}\right)^u\quad(j\geq2).
\]
For $u=0$ set $w_{j,0}=1$; at $j=1$ set $w_{1,u}=0$ for $u>0$.
Thus $K$ has the orthogonal component
$\sum_{j,u}w_{j,u}\langle g_{j,u}(X),g_{j,u}(Y)\rangle$.
The certificate gives rational vectors $\rho_{j,u}$, with denominator
$10^9$.  Translating these components by $\rho_{j,u}$ gives another
positive semidefinite kernel
\[
 K_*(X,Y)=K(X,Y)-h(X)-h(Y)+c_s,
\quad
 h(X)=\sum_{j,u}w_{j,u}\langle\rho_{j,u},g_{j,u}(X)\rangle,
\quad c_s=\sum_{j,u}w_{j,u}\|\rho_{j,u}\|^2.
\]

A pair certificate consists of an integer matrix $V$ indexed by terminal
types, a scalar $\epsilon$, and a nonnegative pair remainder $S$, satisfying
\begin{equation}\label{eq:pair-certificate-interface}
 A(X,Y)-K_*(X,Y)\geq 10^{-9}V_{i(X),i(Y)}-\epsilon+S(X,Y).
\end{equation}
The inequality can use an auxiliary expectation over a rounding of the
fixed pair; $S$ denotes that conditional expectation.  In particular
$S\geq0$ for each original pair.  The scalar $\epsilon$ is explicit and
does not depend on the histories.  Retaining $S$, rather than discarding
it after taking terminal minima, permits the occupation-variance
estimate used in the final step.

\paragraph{Pair recurrence.}
Set $N=256$ and $\delta=1/N$.  At checkpoint $j$ the state is a
four-mode count vector $q=(a,b,c,d)\in\delta\mathbb Z_+^4$ with
$a+b+c+d=t_j$.  A transition from $q^-$ has nonnegative increments
summing to $1/8$.  Its exact cost is the ordered interval cost of
Lemma~\ref{lem:ordered-occupation}, less the stage-$j$ term of $K$,
plus the two stage terms of $h$.  The formula uses only $q^-,q$:
for example $x_j(X)=(c+d)/t_j$, $x_j(Y)=(b+d)/t_j$, and local
fractions are computed from the corresponding increments.

Subtract the local curvature penalty described below and round the
edge cost downward in units $10^{-9}$.  Denote this integer edge
by $e_j(q^-,q)$.  With $D_0(0)=0$ and $D_0(q)=+\infty$ otherwise,
the recurrence is
\begin{equation}\label{eq:pair-bellman}
 D_j(q)=\min_{q^-}\{D_{j-1}(q^-)+e_j(q^-,q)\},
\end{equation}
over all the stated feasible transitions.  The terminal table adds
the downward-rounded value $10^9G(q)$.  The stored implementation uses
the equivalent guard convention explained below.  The matrix $V_{ij}$
is its minimum over all terminal states whose wandering marginals are
compatible with the original type cells $I_i,I_j$.  Specifically the
rounded counts in lattice units may have offsets $-1,0,1,2$ from the
original floor types; all these offsets, clipped to $[0,768]$, are
included.  The complete table, rather than just its minimum over $d$,
also supplies the band inequalities below.

\paragraph{Simultaneous rounding and its error.}
The following construction justifies the use of the entire finite
recurrence for an arbitrary occupation path.  Multiply all counts by
$N$.  For each interval supply $N/8$ units to four mode chains through
two intermediate groups $\{b,c\}$ and $\{a,d\}$.  Put floor and
ceiling bounds on every individual increment, both grouped increments,
and every cumulative chain flow.  The given fractional path is a
feasible flow.  The integral-flow polytope is integral: eliminate a
fractional cycle or path between integral-demand nodes by perturbing
in both directions until an arc reaches an integer bound, and iterate.
This expresses the fractional flow as a convex combination of integral
flows.  Sampling that combination rounds all these coordinates
unbiasedly and into their adjacent mesh values.

Each individual error has second moment at most $\delta^2/4$; each
four-mode error vector has zero sum and second moment at most
$\delta^2$.  Its two wandering-marginal projections, after subtracting
their constant components, are orthogonal unit vectors.  No simultaneous
adjacent rounding of both marginal counts is asserted or needed.
The marginal errors are less than $2\delta$, which explains the four
terminal offsets.

For completeness the continuum allowances in this certificate are
\begin{equation}\label{eq:pair-rounding-constants}
 \epsilon=c_s+\frac{199/16+108/N+c_h}{N^2}-\frac{34546}{10^9},
\end{equation}
where
\[
 c_s=\frac{98392029344961371277721812214247}
 {358347086242825680000000000000000000},\qquad
 c_h=\frac{366846652811424654527326419281947}
 {814425196006422000000000000000000}.
\]
Here $c_h$ bounds rounding of $h(X)+h(Y)$ by its piecewise Hessian.
The following details specify and justify every part of the allowance.

On an unsaturated interval choose an original minimizing run order.
The rounded minimum is no larger than the rounded cost of that fixed order.
At any fractional point of an effective run each coordinate error is a
convex interpolation of two unbiased endpoint errors, hence has second
moment at most $\delta^2/4$.  The sum of absolute Hessian entries of
$BCe^{-d}$ is at most seven.  Its integrated value-rounding error is
therefore at most $(7/8)3\delta^2$.
If $\varepsilon_i$ are the four run-length errors and
$S_i=\varepsilon_1+\cdots+\varepsilon_i$, summation by parts gives
the leading length covariance
\[
 \frac12\sum_{i=1}^3(g_{i+1}-g_i)\E S_i^2,
 \qquad (g_1,g_2,g_3,g_4)=e^{-d}(-C,-B,-BC,0)
\]
or the interchanged order.  Grouped rounding gives
$\E S_i^2\leq\delta^2/4$ for all three partial sums.  The positive
variation of this derivative list is at most one, so this contributes
at most $24\delta^2/8$ over all intervals.  Along the path the three
active derivatives are nondecreasing, with total variation at most
three.  Replacing them by interval-start derivatives costs at most
$3\delta^2$ by Cauchy--Schwarz.  The remaining quadratic length
covariance costs at most $(9/2)24\delta^3$.  In the first interval
that exhausts either mixed budget, use instead the coordinatewise
Lipschitz bound, costing at most $3\delta^2$.  Saturation lies on a
mesh plane: effective lengths are adjacent unbiased roundings, and all
subsequent true and rounded survival values vanish.  At the terminal
state use the original minimizing branch of $BC\min(B,C)e^{-d}/2$.
Its absolute Hessian-entry sum is at most $13/2$, giving
$13\delta^2/16$.  These contributions sum to
$(199/16+108/N)\delta^2$.

For the kernel curvature penalty, use the three orthonormal directions
\[
 \tfrac12(-1,1,-1,1),\qquad
 \tfrac12(-1,-1,1,1),\qquad
 \tfrac12(1,-1,-1,1)
\]
of the zero-sum four-mode subspace, separately for cumulative and interval
counts. Differentiate the negative stage kernel in these six
coordinates. On each spline-piece pair express its polynomial Hessian
in tensor Bernstein form. For clarity, a polynomial on $[0,1]^d$ has
Bernstein representation
\[
 P(z)=\sum_k b_k\prod_{i=1}^d\binom{m_i}{k_i}
                         z_i^{k_i}(1-z_i)^{m_i-k_i}.
\]
The basis weights are nonnegative and sum to one, so the polynomial lies
between its smallest and largest coefficient $b_k$. Affine rescaling
applies this rule on each spline piece.  Each diagonal entry plus the sum of absolute
off-diagonal entries in its row is an upper bound for that row's
quadratic contribution.  Maximize these nonnegative bounds separately
over the cumulative and interval groups, including the Taylor factor
$1/2$.  At a rounded state take the maxima over spline pieces within
four count units of either rounded wandering marginal.  Every possible
segment from the original state to a rounded realization lies in this
neighborhood.  Thus this realized penalty bounds all the rounding
segments of the original state; averaging pays the entire kernel
Taylor loss.  Its rational coefficient is rounded upward.
The same derivative calculation for $h$ gives $c_h$.  The splines are
$C^1$, so the Taylor integral formula remains valid across knots.

All exponentials are enclosed by odd and even Taylor polynomials and
all polynomial coefficients are rational.  To specify the integer
guards, the factor entries have denominator $10^7$ and feature
contractions are rounded to the nearest $10^{-8}$.  If $u,v$ are
two exact contractions, the product error is at most
\[
 (|u|+|v|)/(2\cdot10^8)+1/(4\cdot10^{16}).
\]
The spline partition of unity bounds each contraction by the maximum
absolute factor entry in its seven-row half.  Sum this error over all
active columns and four pairs of halves, add $1/2+u$ integer units
for a block of cumulative degree $u$, and take the ceiling.  This is
the stage guard.  The stored recurrence subtracts $1496$ units at
each stage; the sum of the specified stage guards is smaller by
exactly $34546$.  This uniform offset is the final term in
\eqref{eq:pair-rounding-constants}.  Signed intermediate-product
bounds are checked before fixed-width arithmetic is used.

Apply the rounding to a fixed original pair and let $\zeta$ be its rounded
terminal path cost.  The preceding estimates give
\[
 A-K_*\geq\E[10^{-9}\zeta]-\epsilon.
\]
Since $\zeta\geq V_{ij}$, taking
$S=\E[10^{-9}(\zeta-V_{ij})]$ proves
\eqref{eq:pair-certificate-interface} and its nonnegativity.

\paragraph{Single-history recurrence.}
A supporting direction $v$ for a mean feature gives
\begin{equation}\label{eq:mean-feature-tangent}
 \|\E\Phi\|^2\geq2\langle v,\E\Phi\rangle-\|v\|^2.
\end{equation}
To minimize the resulting sum of affine single-history costs, use
mesh $1/1024$.  If $s_j$ denotes the integer cumulative count, feasibility
is exactly $s_0=0$ and $0\leq s_j-s_{j-1}\leq128$.
An unremembered stage depends on $s_{j-1},s_j$.  For a stage retaining
an earlier count $s_a=q$, its cost is $c_j(q,s_{j-1},s_j)$ and the
recurrence is
\[
 U_j(q,t)=\min_{s:\,0\leq t-s\leq128}
             \{U_{j-1}(q,s)+c_j(q,s,t)\}.
\]
The remembered indices are $1,3,7,12$; at stage $j$ use the largest
such index at most $j-2$, when one exists.  When replacing index $a$ by $b$, first
evaluate stage $b+1$ with the old count and then set
\[
 U_{b+1}^{\rm new}(s,t)=\min_q
      \{U_b^{\rm old}(q,s)+c_{b+1}(q,s,t)\}.
\]
The new saved count is $s_b=s$.  This preserves its last old use and
requires only two counts.  Final minima include every mesh point in
each closed cell $I_i$, including both endpoints.

For the continuum transfer use a single uniform $U\in[0,1)$ and round
each cumulative duration as $\widehat s(t_j)=\lfloor1024s(t_j)+U\rfloor/1024$.
Both cumulative and increment errors are unbiased adjacent roundings.
For a stage function $f$ and raw-coordinate scales $d_k$ (a cumulative
time or interval length), absolute Hessian bounds $M_{kl}$ give error
\begin{equation}\label{eq:unary-rounding-error}
 \frac1{8\cdot1024^2}\sum_{k,l}\frac{M_{kl}}{d_kd_l}.
\end{equation}
This follows from Taylor's theorem and Cauchy--Schwarz; errors at
different checkpoints need not be independent.  Derivatives of the
quadratic spline are bounded by their derivative control coefficients.
The product rule gives all $M_{kl}$.  The exact stage functions are
polynomials in $x_j,r_j,x_a$ multiplying a quadratic spline.  In
particular they involve only $(r_j-x_j)^u$ and
$(x_a-x_{j-1})^v$ with $u+v\leq2$.  Their magnitudes are at most one
on interpolation segments.  This specifies the derivative bounds
without a smoothness assumption at second-derivative knots.
Edges are evaluated in units $10^{-10}$, with $15$ units subtracted
for the three latest-contrast channels and $4+u+v$ for each extra
channel. These cover the floors in the two spline halves, the affine
increment, and each signed multiplication. Subtract the squared-norm
constants from \eqref{eq:mean-feature-tangent} and the allowance
\eqref{eq:unary-rounding-error} at the end, and round the
terminal values downward to units $10^{-9}$.  These are universal
single-history lower bounds on each original type.

\subsection{Retained mean features}
Besides the latest-interval contrast, at stage $j\geq3$ select the
remembered checkpoint $a\leq j-2$.  On the $j$ equal time intervals
the contrast with entries
\[
 v_k=\begin{cases}
 1/a-1/(j-1),&k\leq a,\\
 -1/(j-1),&a<k<j,\\
 0,&k=j
 \end{cases}
\]
is orthogonal to both the constant and the latest-interval contrast.
With time inner product $j^{-1}\sum_k$, its squared norm is
$(j-1-a)/(aj(j-1))$ and its inner product with $X-x_j$ is
$(x_a-x_{j-1})/j$.  Therefore put
\[
 w_a=\frac{4a(j-1)}{j(j-1-a)},\qquad w_0=\frac4{j-1}.
\]
In addition to the latest projected features, the cumulative-degree
one and two summands retain the features with scalar multipliers
\[
 x_a-x_{j-1},\qquad
 (r_j-x_j)(x_a-x_{j-1}),\qquad
 (x_a-x_{j-1})^2
\]
and weights $w_a,2w_0w_a,w_a^2$, respectively.  The mixed degree-two
tensor is the symmetrized product of two orthogonal contrasts, so
these three components and the latest-square component are mutually
orthogonal.  Different checkpoints belong to different summands of
$K$.  They may all be retained simultaneously.

There are two fixed arrays of rational supporting directions, denoted
$a_{j,u}$ and $b_{j,u}$, and an array for the three earlier-contrast
features.  The first array is used with share $\lambda=1/10$.
For the translated latest mean $z=\E g_{j,u}-\rho_{j,u}$, use the
identity
\begin{equation}\label{eq:two-price-decomposition}
 \|z\|^2=
 \lambda(2\langle a,z\rangle-\|a\|^2)
 +\lambda(1-\lambda)\|a\|^2+\|z-\lambda a\|^2.
\end{equation}
Apply \eqref{eq:mean-feature-tangent} with $b$ to the last square.
This introduces the center correction
\[c=2\lambda\sum_{j,u}w_{j,u}\langle a_{j,u},b_{j,u}\rangle.\]
Apply the same supporting inequality to each extra contrast.
The two single-history recurrences give integer lower arrays
$u_i^{(0)}$ and $u_i^{(1)}$ in cost units $10^{-9}$, including the
corresponding translation constants, squared-norm constants and continuum
allowances. The first array bounds the unscaled affine expression from
$a$, so it enters with coefficient $\lambda$; the second bounds the
$b$ expression and the extra contrasts, with coefficient one. The cross
term $c$ is subtracted separately. The completion constant is
\[
 c_0=\lambda(1-\lambda)\sum_{j,u}w_{j,u}\|a_{j,u}\|^2.
\]
Both families of supporting vectors arise from the single identity
\eqref{eq:two-price-decomposition}; they impose no additional assumption
on the history law.

The final degree-zero feature is reserved from both arrays.  If $A_*$
is its supplied rational frame, exact absolute row-sum bounds on $A_*A_*^{\mathsf T}$
give $\|A_*\|\leq1$ in operator norm.  Thus the remaining square dominates
$\|\E[A_*(g_{24,0}-\rho_{24,0})]\|^2$.
Split each closed type cell at the spline knots in its normalized
coordinate $x_{24}=s(3)/3$. On each resulting interval, enclose the
feature for $r_{24}\in[0,1]$ by its quadratic Bernstein control vectors
at $r_{24}=0,1$. Every
actual pair inner product is a convex combination of their pairwise
inner products.  To evaluate these with integers, round each of their
seven coordinates downward at scale $10^8$.  If $m_0$ is the largest
absolute rounded coordinate, subtract $7(2m_0+1)$ from every scaled
dot product.  Expanding the seven products shows that this bounds
all coordinate-rounding errors.  Take the minimum and round down
to cost scale $10^9$.  The resulting integer matrix $Z$ satisfies
the rigorous lower bound $10^{-9}p^{\mathsf T}Zp$ for this square.

\subsection{Continuation and allocation of nonnegative remainders}
Two elementary principles organize all continuation credits in the
certificate.  They are expectation statements for independent copies
of one law; their assembled matrix need not be a pointwise lower
bound for a deterministic pair.

\begin{lemma}[Allocation by independent tilting]\label{lem:tilt-allocation}
Let $R(X,Y)\geq0$.  For each class $c$ of individual histories suppose
that every common law $\nu$ supported on $c$ satisfies
\[
 \E_{\nu\otimes\nu}R\geq C_c(\E_\nu g_c)^2,
 \qquad C_c\geq0,\quad g_c\geq0.
\]
Let $a_c(X)\geq0$ vanish outside $c$ and satisfy
$\sum_ca_c(X)^2\leq1$.  Then
\[
 \E_{\mu\otimes\mu}R\geq
                  \sum_c C_c(\E_\mu[a_cg_c])^2.
\]
\end{lemma}
\begin{proof}
Cauchy--Schwarz gives $\sum_ca_c(X)a_c(Y)\leq1$.
Multiply by $R\geq0$, take expectations, and apply the class inequality
to the law obtained by weighting $\mu$ by $a_c$.  A zero-mass tilt
contributes zero.  The two tilted samples are independent because the
weight factors into an individual function for each sample.
\end{proof}

\begin{lemma}[Restart credit]\label{lem:occupation-restart}
Suppose every independent pair from a common law on a class satisfies
$\min(B(3),C(3))\geq k$ for some $0<k\leq1$, and
$F(3)\geq g(X)g(Y)$, where $g\geq0$ is individual.
If $\ell_6$ lower-bounds $\E\int_0^6F$ for every common binary
history law, then
\[
 \E T\geq k(\ell_6-1/2)(\E g)^2.
\]
\end{lemma}
\begin{proof}
For increments $u,v,w$ after time three define
\[
 H_r=(1-u/r)_+(1-v/r)_+e^{-w/r},\quad
 l_r=\min((1-u/r)_+,(1-v/r)_+),\quad V_r=rH_rl_r/2.
\]
If $m=\min(B(3),C(3))$, then $F(3+s)\geq F(3)H_m(s)$.
Put $l=l_r$ and $L=\max((1-u/r)_+,(1-v/r)_+)$. The surplus
density $H_r+V_r'$ is nonnegative; after division by
$e^{-w/r}$, its values are $lL$, $lL(1-l/2)$, $0$, and
$l(L-l/2)$ for joint waiting, joint wandering, depletion of the
smaller budget, and depletion of the larger budget.  Each increases
with $r$, since both budgets and the exponential do.  Thus the
surplus at $r=m$ dominates that at $r=k$.
At time $3+6k$, the actual remaining smaller budget is at least
$m l_m(6k)$ and survival is at least $F(3)H_m(6k)$.  Hence its
terminal potential is at least $F(3)V_m(6k)$.  Pay that potential
from one further unit, using Lemma~\ref{lem:free-tail}.
The horizon is at most $3+6k+1\leq10$.  Integration therefore gives
$T\geq F(3)\int_0^{6k}(H_m+V_m')\,ds$, and monotonicity in $m$
gives
\[
 T\geq F(3)\int_0^{6k}(H_k+V_k')\,ds
 \geq g(X)g(Y)\left(\int_0^{6k}H_k\,ds-k/2\right)
\]
after taking the expectation through the nonnegative density.
More explicitly, first tilt by $g$, then integrate that density;
its integral is bounded below by the displayed difference.  Time
rescaling $s=kt$ under the tilted common law gives the assertion.
No frequent-label reclassification of the suffix is made.
\end{proof}

Here the auxiliary coefficient is
\[
 \ell_6=\frac{810868782043449}{10^{15}}.
\]
It is certified by the same pair and single-history recurrences,
with the six-unit continuation described next; its proof does not
use the restart lemma and hence is not circular.

\paragraph{A six-unit continuation.}
For durations restricted to $[a,b]\subseteq[0,3]$, define
\[
 m(a,b;t,c)=\min_{a\leq z\leq b}
 \left\{c-z+\frac{z^2}{t}
                   -\frac{(z-a)(b-z)}{b-a}\right\},
\]
where the last term is zero when $a=b$.  This scalar quadratic is
minimized exactly at an endpoint or its stationary point.
For two independent wandering sets of durations with mean $z$,
their expected overlap is at least $z^2/t$.  Separate convexity gives
$\E\max(S_X,S_Y)\leq z+(z-a)(b-z)/(b-a)$: interpolate each variable
to the endpoints, preserving its mean.  Consequently the conditional
expected smaller budget at time three is at least
$\theta=m(a,b;3,1)$.

At additional time $u$, condition each player on its current role
$k\in\{0,1\}$ and its intervening wandering fraction belonging to
$[\alpha,\beta]\subseteq[0,1]$.  The conditional samples remain
independent with the same law.  Put
$\kappa=m(\alpha,\beta;1,0)\leq0$.  Their expected smaller budget
at time $3+u$ is at least $\theta+u\kappa$, by adding overlap lower
bounds and using $\max(x+x',y+y')\leq\max(x,y)+\max(x',y')$.
Define
\[
 g_{u,k}(z)=e^{-z}(1-kz/2)z(z-u)_+,\qquad 0\leq z\leq1.
\]
For equal current roles, transporting the initial survival or using
the current survival gives two lower rates for $F+G'$, where
$m_t=\min(B(t),C(t))$:
\[
 e^{1-b}g_{u,k}(m_3),\qquad
 e^{1-b-u\beta}g_{0,k}(m_{3+u}).
\]
The first follows from $F(3+u)\geq F(3)(1-u/m_3)_+$ and
$m_{3+u}\leq m_3$; the second follows from
$e^{-d}=e^{1-\max(s_X,s_Y)}e^{-m}$ when $m>0$.

Let $\underline g_{u,k}$ be any convex nondecreasing minorant of
$g_{u,k}$.  Jensen's inequality therefore gives the larger of
\[
 e^{1-b}\underline g_{u,k}([\theta]_+),\qquad
 e^{1-b-u\beta}\underline g_{0,k}([\theta+u\kappa]_+)
\]
as a conditional rate.  The certificate uses time mesh $1/128$ and
the lower convex hull of downward-rounded ordinates on the same
budget mesh, decreased by $3/(8\cdot128^2)$ before taking the hull
and then clipped below at zero.  This is a valid minorant: on the
active branch $g''\leq3$, its kink is a mesh point, and the ordinary
linear-interpolation error is at most $3/(8\cdot128^2)$.
Monotonicity of the finite hull is checked by integer differences.

At each time cell use its right endpoint; both rate expressions
decrease with that endpoint.  Partition the intervening fraction
into $1$, $2$, or $4$ equal bands.  If the rate coefficients for the
disjoint role/fraction classes are $c_r\geq0$, then their unknown
probabilities $q_r$ satisfy
\[
 \sum_r c_rq_r^2\geq\left(\sum_r c_r^{-1}\right)^{-1},
 \qquad\sum_rq_r=1,
\]
with value zero when any $c_r=0$.  Combine coefficients successively
using $ab/(a+b)$.  Drop cross-class pairs, whose surplus is nonnegative.
Use the best of the three fixed partitions and sum the lower rates
over $0\leq u\leq2$.  The potential at time five is paid by
$[5,6]$.  This defines a rational lower coefficient $c(a,b)$ for
$\E[\int_3^6F-G(3)]$ under every common law on the band.
The construction uses degree-$25$ lower Taylor enclosures for
exponentials, downward-rounded ordinates in units $10^{-12}$, and
a final downward rounding to units $10^{-9}$.

To specify the finite check for $\ell_6$, let $Z$ be the reserved
terminal-feature matrix and $u^{(0)}$ the first array of affine lower
bounds for single histories, as defined above.  For each supplied
partition $\mathcal P$ of all $769$ types, let $A^{\mathcal P}_{ij}$
equal $c(l/256,\min(3,r/256))$ if $i,j$ lie in its common band
$[l,r)$, and zero otherwise.  The $63$ nonnegative integer partition
weights sum to $100000$. Let $\alpha_{\mathcal P}$ be the corresponding
integer weight divided by $100000$. Form the downward-rounded matrix
\[
 W^{(6)}=V+Z+
 \left(\left\lfloor\frac{u_i^{(0)}+u_j^{(0)}}{20}\right\rfloor\right)_{ij}
 +\left\lfloor10^9\sum_{\mathcal P}\alpha_{\mathcal P}
                                       A^{\mathcal P}\right\rfloor.
\]
The auxiliary certificate supplies an integer type-feature matrix
$F^{(6)}$, a positive integer scale $s_6$, and an integer stride $k_6$.
With $g(i)=\lfloor i/k_6\rfloor$, the finite comparisons are
\[
 \frac{W^{(6)}_{ij}}{10^9}
 -\frac{\langle F^{(6)}_{g(i)},F^{(6)}_{g(j)}\rangle}{10^9s_6^2}
 \geq\ell_6+\epsilon\qquad(0\leq i,j\leq768).
\]
Their expectation and positivity of the factored type kernel prove
$\ell_6$.  Its only analytic inputs are the preceding six-unit
argument, the pair rounding, and positivity of the stated kernels.

\paragraph{The continuation matrix.}
Every class is a consecutive set $[l,r)$ of terminal types, with
duration endpoints $a=l/256$ and $b=\min(3,r/256)$.
For a low-duration class, $b=r/256<1$, one may take
$k=1-b$ and $g(X)=1-s(3)$ in Lemma~\ref{lem:occupation-restart}.
For a high-duration class, $a=l/256>2$, take
$k=a-2$ and $g(X)=(s(3)-2)e^{3/2-s(3)}$.
Indeed the smallest feasible overlap at time three is
$\max(0,s_X(3)+s_Y(3)-3)$, and $F(3)$ increases with that overlap.
On a class with constant $g=1$ one may instead take the larger of
$c(a,b)$ and the restart bound with the minimum of $g$ on the class.

The supplied $1449$ classes specify these three possibilities and
nonnegative amplitudes $a_{ic}$ in units $1/60000$.  Their squared
row sums are at most one.  Lower-round $C_c$ to units $10^{-9}$,
its square root to units $10^{-6}$, and $g_c$ on each closed cell
to units $10^{-8}$.  First round their product $\sqrt{C_c}g_c(i)$
down to units $10^{-6}$, then multiply by $a_{ic}$ and round down
to the same units; denote the result by $t_{ic}$.
Lemma~\ref{lem:tilt-allocation} gives a matrix $T_{ij}$ satisfying
\[
 \E T\geq\sum_{i,j}p_ip_jT_{ij},\qquad
 T_{ij}=\sum_c t_{ic}t_{jc}
\]
before the harmless final downward rounding.  Every support and
squared row budget is checked exactly.

\subsection{Terminal assembly and occupation bands}
Let $W_{ij}$ now denote the assembled integer matrix
\begin{equation}\label{eq:terminal-integer-assembly}
 W_{ij}=V_{ij}+Z_{ij}
       +\left\lfloor\frac{u_i^{(0)}+u_j^{(0)}}{20}\right\rfloor
       +\lfloor10^9T_{ij}\rfloor.
\end{equation}
All indices refer to the original terminal types.  From the preceding
inequalities,
\begin{equation}\label{eq:assembled-physical-bound}
 \frac{\E\tau}{n}\geq-\epsilon+c_0-c+
 p^{\mathsf T}\left(10^{-9}W+
      \frac{u^{(1)}\boldsymbol1^{\mathsf T}
                    +\boldsymbol1(u^{(1)})^{\mathsf T}}{2\cdot10^9}
             \right)p
 +\E S+\E\int_0^3(D_n-F)\,dt-o(1).
\end{equation}
The mean features and the tail allocation have used different
nonnegative quantities.  The remainder $S$ and the directed repeat
surplus are still available.

\paragraph{Occupation bands.}
In the repeated-visit argument, a fixed history is called the
\emph{focal history}, and an independently sampled opposing history is called
the \emph{tester}. A tester band is a consecutive set $\mathcal B=[l,r)$ of
original terminal types.  The certificate supplies $64$ such bands,
with rational constants $H_{\mathcal B},\sigma_{\mathcal B}\geq0$.
They are defined by the following finite support check on the full
terminal-state recurrence: for every $i,j\in\mathcal B$ and every
compatible rounded terminal state with joint-wandering count $d$,
\begin{equation}\label{eq:band-state-check}
 10^{-9}(D_{24}(q)+\lfloor10^9G(q)\rfloor-V_{ij})
 \geq H_{\mathcal B}+\sigma_{\mathcal B}
                    \left(d-\frac{ij}{3\cdot256^2}\right).
\end{equation}
The stored band ordinate is the minimum of the left side after
moving the type-product term to that side, for each possible $d$.
Hence checking all these ordinates proves exactly
\eqref{eq:band-state-check}.  The comparisons include all four
terminal offsets and all boundary types.

If a tester drawn conditionally from $\mathcal B$ has wandering
probability $m(t)$, put
$\bar m=\frac13\int_0^3m$ and
$V_{\mathcal B}=\int_0^3(m-\bar m)^2$.
Unbiased pair rounding preserves $d$ in expectation.  Independence
of the two original conditional testers gives
$\E d=\int m^2=3\bar m^2+V_{\mathcal B}$, whereas
$\E[ij]/(3\cdot256^2)\leq3\bar m^2$.
Thus
\begin{equation}\label{eq:band-variance}
 \E[S\mid\mathcal B,\mathcal B]
       \geq H_{\mathcal B}+\sigma_{\mathcal B}V_{\mathcal B}.
\end{equation}
The nonnegative shares $w_{\mathcal B}$ satisfy
$\sum_{\mathcal B\ni i}w_{\mathcal B}\leq1$ for every type.
They charge $S$ at most once on every pair.  The final certificate
uses $25$ positive shares; their values, rather than an optimization
over shares, are part of its fixed data.

\subsection{One repeated-visit inequality}
Only the following singleton argument is needed for all the repeat
coefficients in the final certificate.  A \emph{singleton occurrence}
is a visit to a rare label that occurs exactly once in the indicated
focal prefix.  No hypothesis is imposed on the multiplicities of other
labels or on the number of the tester's frequent labels.

\begin{lemma}[Singleton deficit]\label{lem:singleton-deficit}
Fix a focal prefix with wandering duration $1<x<2$ and independently
sample a tester whose wandering duration on $[0,3]$ is at most $Y$,
where $0<Y<1$.
Let $m(t)$ be the tester's conditional wandering probability,
$r=\frac13\int_0^3m$, and $V=\int_0^3(m-r)^2$.
If $x>2Y$, put
\[
 \lambda=\max(0,1-(x-1)/Y),\quad
 M=2-x-\lambda x,\quad
 E=(1-2\lambda)(2-x)+\lambda^2x-M^2/3.
\]
Let $z$ be the mixed duration when the focal player wanders and the
tester waits, and let $s$ be the number of distinct focal labels in
those tests divided by $n$.  Then
\begin{equation}\label{eq:singleton-bound}
 \E[\min(z,1)-s]\geq[rM-\sqrt{EV}]_+.
\end{equation}
\end{lemma}
\begin{proof}
Let $D$ be the focal distinct rare-label fraction and $u$ its singleton
fraction; thus $0\leq u\leq D\leq1$.
Counting gives $x\geq u+2(D-u)$, hence
$D\leq\min(1,(x+u)/2)$.  Let $I$ be the singleton indicator, extended
by zero to $[0,3]$, and let $X$ be the focal-prefix wandering indicator.
A singleton at a time when the tester wanders is missing from the
mixed distinct set.  Denote the tester's wandering indicator by $Y_*$.
If $d=\int XY_*\leq Y$, the chord inequality
$\min(x-d,1)\geq1-\lambda d$ therefore gives
\[
 \E[\min(z,1)-s]\geq1-D+\int(I-\lambda X)m.
\]
Centering the last integrand and applying Cauchy--Schwarz bounds this
below by
\[
 f(u)=\frac{(2-x-u)_+}{2}+r(u-\lambda x)
       -\sqrt{E(u)V},\quad
 E(u)=(1-2\lambda)u+\lambda^2x-(u-\lambda x)^2/3.
\]
We show that its positive lower bound is minimized at $k=2-x$.
There is nothing to prove if $f(k)\leq0$.  Otherwise put
$q=k-\lambda x>0$, $A=1-2\lambda$, and
$B=\lambda(1-\lambda)x$.  The derivative of
$E(u)/(u-\lambda x)^2$ has sign
$-[A(u-\lambda x)+2B]$, which is negative on $u\geq k$:
if $A<0$, use $u\leq1$ to bound the bracket below by
$1-\lambda(2-x)>0$.
Thus $f(u)\geq f(k)$ for $u\geq k$.

For $u\leq k$, concavity of $\sqrt{E(u)}$ yields
\[
 f(u)-f(k)\geq(1/2-r+\sqrt V(\sqrt E)'(k))(k-u).
\]
If the derivative is nonnegative the bracket is positive since
$r\leq Y/3<1/3$.  Otherwise use
$\sqrt V<rq/\sqrt{E(k)}$; it suffices that
$(1-r)Aq+(1-2r)B-q^2/3\geq0$.  This decreases in $r$, so take
$r=Y/3$. In the nonsaturated case write $x=1+\xi$, $v=1-\xi$,
$Y=\xi+vt/2$, with $\xi,t\in[0,1]$. After multiplication by $3Y^2$
the expression becomes
\[
 \xi v\left\{\frac{v^2t^2(5-t)}4
       +\frac{\xi v(4+2t-t^2)}2+\xi^2(2-t)\right\}\geq0.
\]
In the saturated case $\lambda=0$, the derivative is already
nonnegative.  This proves \eqref{eq:singleton-bound}, including its
positive part because the deficit itself is nonnegative.
\end{proof}

\begin{lemma}[Product of mixed-test complements]\label{lem:mixed-products}
Suppose $0\leq p_i\leq s\leq1$ and $\sum_i p_i\leq z<2$.
For $0<z\leq1$ and $1\leq z<2$, respectively,
\[
 \prod_i(1-p_i)-(1-z)\geq(z-s)C(z),\qquad
 \prod_i(1-p_i)\geq(1-s)K(z),
\]
where
\[
 C(z)=1-\frac{1-e^{-z}}z,\qquad K(z)=\min(e^{-z},1-z/2).
\]
The first assertion is used when $s\leq z$.  The function $C$ is
increasing, $K$ is decreasing, and $C(1)=K(1)$.
\end{lemma}
\begin{proof}
When $s=0$, every $p_i$ is zero and both inequalities are immediate.
For $s>0$, add terms in $[0,s]$ until their sum is
$z$, which only reduces the product.  Integrating the derivative of
$\prod_i(1-tp_i)$ gives
\[
 \prod_i(1-p_i)-1+z
 =\sum_i p_i\int_0^1\left(1-\prod_{j\ne i}(1-tp_j)\right)dt.
\]
The integrand is at least $1-e^{-t(z-p_i)}$, and concavity bounds
this by $(1-p_i/z)(1-e^{-tz})$ from below.  Summing and using
$\sum_i p_i^2\leq sz$ gives the result.

For the second inequality order the $p_i$ decreasingly and put
$q=p_2$.  Remove the first factor, using $1-p_1\geq1-s$.
Every remaining term is at most $q$, and their sum is at most
$z-q$.  The chord bound for $\log(1-u)$ on $[0,q]$ gives a
remaining product at least $(1-q)^{z/q-1}$, for $0<q\leq z/2$.
Its logarithmic derivative has the sign of $1-zD(q)$, where
\[
 D(q)=\int_0^1\frac{1-u}{1-qu}\,du
\]
is increasing.  Its minimum therefore occurs at an endpoint,
whose values are $e^{-z}$ and $1-z/2$.  The cases $q=0$ or $s=1$
follow by continuity or directly.  The monotonicity assertions
follow from these formulas; for $C$ use
$C(z)=\int_0^1(1-e^{-tz})dt$.
\end{proof}

These inequalities apply to the distinct tests at \emph{each} frequent
waiting label: each tested fraction is at most the union-distinct
fraction $s$, even when those sets overlap.  No product is replaced
by a single union complement.  Multiplication by the other direction
and the joint-wandering factor gives a directed excess above $F$.
For a tester of total wandering duration at most $Y$, those factors
are at least $1-Y$, since $c+d\leq Y$ implies
$(1-c)e^{-d}\geq1-Y$.  The two directed excesses add without
double counting, by expanding the product and dropping its
nonnegative cross term.

\paragraph{Integration in focal wandering volume.}
Fix the entire focal history first.  Its cumulative wandering volume
$x(t)=\int_0^tX$ has a generalized inverse $t_x$ depending only on
that history.  For any nonnegative directed excess $R_{XY}(t)$,
\[
 \int_0^3R_{XY}(t)\,dt\geq\int_0^3X(t)R_{XY}(t)\,dt
                     =\int_0^{x(3)}R_{XY}(t_x)\,dx.
\]
Thus the tester at $t_x$ retains its original conditional band law,
with the same mean and variance on $[0,3]$.  The discrete identity
enumerates focal wandering steps; endpoint interpolation changes
normalized integrals by $o(1)$ uniformly.

Suppose the focal event guarantees $x(3)\geq a>\max(1,2Y)$.
Partition $[\max(1,2Y),\min(a,2)]$ into $64$ equal volume cells.
Discard the first cell, and also the last cell when its right endpoint
is two; all other cells are retained.  For a retained
cell $[l,u]$, set
\[
 \begin{aligned}
 k_{l,u}&=(1-Y)\min\{C(\min(1,l-Y)),K(u)\},\\
 M_*&=\min(M(l),M(u)),\qquad
 R_* =\max\left(\frac{E(l)}{M(l)^2},\frac{E(u)}{M(u)^2}\right).
 \end{aligned}
\]
The singleton profile on this entire cell is at least
$[rM_*-M_*\sqrt{R_*V}]_+$.
To verify the endpoint assertion, write $x=1+v$ on the nonsaturated
branch.  Here $M$ increases and
\[
 \frac{E}{M^2}+\frac13
 =\frac{v(1-v)+2(Y-v)^2}{v(1+v-2Y)^2}.
\]
Its derivative is nonpositive: with $w=Y-v$ and $a=1-v-2w>0$,
its negative numerator is
$3v^2a+2vw(2-3w)+2w^2(1-2w)\geq0$.
On the saturated branch $M=2-x$ decreases and
$E/M^2=1/(2-x)-1/3$ increases.  The branches agree at $1+Y$.
The claimed endpoint lower profile follows.

Let $\mathcal A$ be a focal band whose histories satisfy the stated
duration condition, and let $\mathcal B=[l,r)$ be the tester band,
with $Y=r/256<1$. Assume
$p(\mathcal A)\geq\rho p(\mathcal B)$ for some $\rho>0$;
the case $p(\mathcal B)=0$ contributes zero.
Combining both directed orders and the unused term
$\sigma_{\mathcal B}V_{\mathcal B}$ in
\eqref{eq:band-variance} gives a valid repeat coefficient
\begin{equation}\label{eq:volume-repeat-coefficient}
 \theta_{\mathcal B}\leq
 \inf_{v\geq0}\left\{\sigma_{\mathcal B}v^2+
 \sum_{[l,u]}2\rho(u-l)k_{l,u}
                    [YM_*/3-e_{l,u}v]_+\right\},
\end{equation}
where $v$ represents $\sqrt{V_{\mathcal B}}$ and $e_{l,u}$ is any
rational upper bound on $M_*\sqrt{R_*}$.
All breakpoints are rational.  Sorting them and minimizing the
quadratic on each interval evaluates the right side exactly.
The certificate encloses square roots upward by integer square roots
and exponentials downward by Taylor polynomials.  All $13$ final
coefficients satisfy \eqref{eq:volume-repeat-coefficient} using this
one construction.

The formula uses the upper tester wandering duration $Y$. For its
actual conditional mean duration $\nu\leq Y$, the desired contribution
is zero when $\nu=0$. Otherwise put $t=\nu/Y$. Each hinge satisfies
\[
 \begin{aligned}
 [\nu M_*/3-e_{l,u}v]_+
 &=t[YM_*/3-e_{l,u}(v/t)]_+\\
 &\geq t^2[YM_*/3-e_{l,u}(v/t)]_+,
 \end{aligned}
\]
and the variance term scales quadratically.
Consequently the additional contribution is at least
\[
 \theta_{\mathcal B}\left(\sum_{k=l}^{r-1}\frac{k}{r}p_k\right)^2.
\]
Indeed $\nu\geq\sum_{k=l}^{r-1}kp_k/(256p(\mathcal B))$ and
$Y=r/256$.  The zero-mass case contributes zero.
The occupation share uses the indicator that both types lie in the
band; a directed repeat share uses the indicator that its tester's
type lies in the band.  Thus the same coverage rule
$\sum_{\mathcal B\ni k}w_{\mathcal B}\leq1$ charges both the
occupation remainder and the directed excess at most once.
The retained mean features were components of $K_*$ and consume
neither resource.

\subsection{The terminal quadratic certificate}
Define the full rational matrix
\[
 H=10^{-9}W+
 \frac{u^{(1)}\boldsymbol1^{\mathsf T}
                    +\boldsymbol1(u^{(1)})^{\mathsf T}}{2\cdot10^9}
 +\sum_{\mathcal B}w_{\mathcal B}H_{\mathcal B}
                     \boldsymbol1_{\mathcal B}\boldsymbol1_{\mathcal B}^{\mathsf T}.
\]
The data specify a rational $\gamma$, an integer $769$-by-$768$
matrix $F_*$, and an integer matrix $P$ with
\begin{equation}\label{eq:final-terminal-comparison}
 H_{ij}\geq\gamma+(F_*F_*^{\mathsf T})_{ij}/10^{18}+P_{ij}/10^{17}
 \qquad(0\leq i,j\leq768).
\end{equation}
Concretely the stored $P$ has entries
\[
 P_{ij}=f_{\max(i,j)}+g_{\min(i,j)}
              +\sum_{[l,r)}a_{lr}\boldsymbol1_{\{i,j\in[l,r)\}},
\]
where $f$ is nonnegative and nonincreasing, $g$ is nonnegative and
nondecreasing, and $a_{lr}\geq0$.  Consecutive differences of $f$
and $g$ express its first two terms as nonnegative sums of prefix
and suffix indicator outer products.  Thus $P$ is positive
semidefinite without a numerical eigenvalue test.  Put
\[
 Q_0=F_*F_*^{\mathsf T}/10^{18}+P/10^{17},\qquad
 C=-\epsilon+c_0-c+\gamma.
\]
Equations \eqref{eq:assembled-physical-bound}--\eqref{eq:final-terminal-comparison}
give the occupation lower bound $C+p^{\mathsf T}Q_0p-o(1)$.

For each of $13$ selected tester bands the supplied rational data
include a focal band $\mathcal A$, a ratio $\rho>0$, and $\eta>0$.
They verify, at one common rational cutoff $d>0$,
\begin{equation}\label{eq:mass-ratio-separation}
 \inf_{p\geq0,\,\boldsymbol1^{\mathsf T}p=1}
 \{p^{\mathsf T}Q_0p+\eta[p(\mathcal A)-\rho p(\mathcal B)]\}>d.
\end{equation}
It follows that $p(\mathcal A)>\rho p(\mathcal B)$ whenever
$p^{\mathsf T}Q_0p\leq d$.  These mass ratios are consequences of
the low-cost sublevel; they are not restrictions on admissible strategies.
For $\mathcal B=[l,r)$, let
$v_{\mathcal B,k}=(k/r)\boldsymbol1_{\{l\leq k<r\}}$ and
\[
 Q_1=Q_0+\sum_{\mathcal B}w_{\mathcal B}\theta_{\mathcal B}
                                      v_{\mathcal B}v_{\mathcal B}^{\mathsf T}.
\]
The two cases of the sublevel argument and the allocated repeat
inequalities prove, uniformly over strategies,
\begin{equation}\label{eq:final-asymptotic-lower-reduction}
 \frac{\E\tau}{n}\geq C+
 \min\left\{d,\inf_{p\in\Delta_{769}}p^{\mathsf T}Q_1p\right\}-o(1),
\end{equation}
where $\Delta_{769}=\{p\in\R^{769}:p\geq0,\boldsymbol1^{\mathsf T}p=1\}$.

Every finite minimization in this last step uses the following identity.
For a positive semidefinite $Q$, a rational probability vector $q$,
and a rational vector $a$,
\begin{equation}\label{eq:simplex-affine-certificate}
 \inf_{p\in\Delta_{769}}(p^{\mathsf T}Qp+a^{\mathsf T}p)
 \geq\min_i\{2(Qq)_i+a_i\}-q^{\mathsf T}Qq.
\end{equation}
Expand $(p-q)^{\mathsf T}Q(p-q)\geq0$ and then average the coordinate
inequalities with weights $p_i$.  An optimizing $q$ is unnecessary.
This identity proves all the separators and the final lower bound.

The exact final comparison gives
\begin{multline*}
 C+\min\left\{d,\inf_{p\in\Delta_{769}}p^{\mathsf T}Q_1p\right\}\\
 \geq
 \frac{8163207135122040461008408327849822185679140761015659592225673271581568829821}
 {10058865578745984000000000000000000000000000000000000000000000000000000000000}
\end{multline*}
This rational number is at least $L_\infty$.
Apply \eqref{eq:final-asymptotic-lower-reduction} to any sequence of
strategies approaching $M_n$.  This proves
Theorem~\ref{thm:best-asym-lower}.

The finite data are specified in Appendix~\ref{app:verification},
Table~\ref{tab:asymptotic-lower-data}.

\section{Optimality within complete blocks}\label{sec:block}
We determine what temporal correlations can achieve when each synchronized
block consists entirely of waiting at one location or visiting all but one
location exactly once. Anderson--Weber remains asymptotically optimal
throughout this class, even with arbitrary private memory. Together with the
upper bound in Section~\ref{sec:best-asym-upper}, this shows that the block
restriction incurs a loss proportional to the number of locations.

A \emph{complete-block strategy} uses synchronized blocks of $n-1$
visits after the first day. In each block a player either visits one
location throughout or visits $n-1$ distinct locations. The block types,
waiting locations and tour orders may have arbitrary temporal correlations
and use arbitrary private memory. The two players still sample independently
from one law. Let $M_n^{\rm block}$ be the infimum in this class.

\begin{theorem}[Correlated complete-block optimality]\label{thm:block}
\[
 \lim_{n\to\infty}\frac{M_n^{\rm block}}n=c_{\rm AW}.
\]
\end{theorem}
\begin{proof}
Fix $K$ complete blocks and classify labels over that horizon. A waiting
block uses a frequent label for all large $n$. The only frequent labels
are among the at most $K$ waiting locations; tours visit these labels only
$O_K(1)$ times in total. Thus the first visit and these exceptions have
vanishing normalized duration. Before the first block with different
types, let $j$ count preceding simultaneous tours. The occupation bound
of Corollary~\ref{lem:asympermanent} gives the following survival lower
bounds, uniformly over private schedules, up to $o(1)$: at progress
$s\in[0,1]$ within a block, they are $e^{-j}$ for joint waiting,
$e^{-j-s}$ for joint touring, and $e^{-j}(1-s)$ for different types.
Use zero after the first differing block. These formulas define an
auxiliary survival function depending only on the two block-type strings.

Condition on the two private type strings having a specified common prefix.
The auxiliary survival weight is determined by that prefix. The remaining
private strings are still independent with the same conditional law, so
the next types have a common waiting probability $p$. This conditioning
concerns the private strings, not actual nonmeeting. Put $q_0=e^{-1}$.
The auxiliary cost of the next block per unit of survival and its surviving fraction are
\[
 a(p)=p+(1-p)^2(1-q_0),\qquad
 b(p)=p^2+(1-p)^2q_0.
\]
For $p<1$, substituting $r=p/(1-p)$ gives
\[
 \frac{a(p)}{1-b(p)}
 =\frac{r^2+r+1-q_0}{2r+1-q_0}\geq c_{\rm AW}.
\]
Differentiation of this scalar quotient yields \eqref{eq:awconst}.
The inequality $a(p)\geq c_{\rm AW}(1-b(p))$ also holds at $p=1$.

Let $S_K$ and $V_K$ be the terminal value and integral of the auxiliary
survival through $K$ blocks, averaged over the independent private type
strings. Summing the last inequality over common
prefixes telescopes to $V_K\geq c_{\rm AW}(1-S_K)$. Nonincreasing
survival also gives $V_K\geq KS_K$, whence
\[
 V_K\geq\frac{Kc_{\rm AW}}{K+c_{\rm AW}}.
\]
The occupation errors are uniform for fixed $K$, so averaging over any
strategy and then taking its infimum preserves this bound up to $o(1)$.
Let $n\to\infty$ and then $K\to\infty$ to obtain the lower bound.

For the upper bound, use the Anderson--Weber strategy with independent
block types and fresh tour orders. Its limiting one-block cost and survival
are precisely $a(p),b(p)$. For every pair of distinct physical homes,
fresh private tour orders give the same one-block cost and survival law;
this law therefore persists after each failure. The renewal coefficient is
$a(p)/(1-b(p))$.
Choosing its minimizing $p$ attains $c_{\rm AW}$.
\end{proof}

Together with Theorems~\ref{thm:best-asym-upper} and
\ref{thm:best-asym-lower}, this proves Theorem~\ref{thm:asymptotic-main}.
In particular,
\begin{equation}\label{eq:linear-gap}
 \liminf_{n\to\infty}\frac{M_n^{\rm block}-M_n}{n}
 \geq c_{\rm AW}-U_\infty>0.00042516.
\end{equation}
Since $M_n^{\rm block}=O(n)$, the loss is $\Theta(n)$. Arbitrary
correlations among complete blocks cannot remove this leading-order gap.

\section{Comparisons across graph sizes}\label{sec:monotone}
We construct couplings that transfer strategies between different graph
sizes while preserving independent private randomization. They prove strict
monotonicity when the larger graph size is a multiple of the smaller and
monotonicity for sufficiently short truncated meeting times. The two
arguments make explicit the conditions under which such transfers preserve the information
available to each player.

\begin{theorem}[Strict monotonicity under divisibility]\label{thm:div}
If $n,k\geq2$ are integers and $N=kn$, then
\begin{equation}\label{eq:div}
 M_N-M_n\geq\frac1n-\frac1N>0,\qquad R_n\leq R_N.
\end{equation}
Every symmetric strategy on $K_N$ induces one on $K_n$ with a
stochastically no larger meeting day.
\end{theorem}
\begin{proof}
Each player samples the given virtual strategy on $[N]$, and independently
samples a uniform map to its $n$ physical locations having $k$ virtual
labels in every fiber. It visits the image of each virtual visit.

For a coupling, let $f$ be a uniform balanced map and $\pi$ an independent
uniform permutation of $[N]$; set $g=f\circ\pi$. Conditional on any
$f$, the map $g$ is uniform over balanced maps, so $f$ and $g$ are
independent. Hence this coupling realizes the independently implemented
physical strategies. Let $X,Y$ be the independent virtual sequences. Whenever
$X_t=\pi(Y_t)$, one has $f(X_t)=g(Y_t)$. Thus the physical meeting day
is pathwise no larger. The virtual and physical first-day meeting
probabilities are $1/N$ and $1/n$. For finite-mean virtual strategies,
summing survival probabilities gives
an expected-time improvement at least $1/n-1/N$. Taking the infimum
over virtual strategies proves the first inequality.

Conditional on $X_1\ne\pi(Y_1)$, the probability over $f$ that
$f(X_1)\ne f(\pi(Y_1))$ is $(N-k)/(N-1)$, independent of the particular
sequences and relative permutation. Physical first-day failure implies
virtual first-day failure, so conditioning on the former preserves the
virtual law conditional on the latter. The same pathwise domination of
the additional meeting time proves $R_n\leq R_N$.
\end{proof}
Equal fibers are essential to this coupling. With one doubled fiber in
a map from $n+1$ labels, $f$ and $f\circ\pi$ share its doubled physical
location and are not independent.

For an integer $h\geq1$, let $M_{n,h}$ be the infimum of
$\E\min(\tau,h)$ on $K_n$.
\begin{theorem}[Short-horizon monotonicity]\label{thm:shortmono}
If $N>n$ and $h\leq n+1$, then $M_{n,h}\leq M_{N,h}$.
\end{theorem}
\begin{proof}
Only the first $h-1$ visits enter this objective. Each such private
prefix uses at most $n$ distinct labels, which can be relabeled in order
of first use into $[n]$. Transfer the given law on these prefixes from
$K_N$ to $K_n$.

For a fixed pair of prefixes, start with a uniform relative permutation
on $[N]$ and delete row and column $j$ successively for
$j=N,\ldots,n+1$. If $j$ is fixed, delete that match; otherwise
reconnect the former partners of the deleted row and column. Every
permutation on $[j-1]$ has exactly $j$ preimages under this operation,
so the reduced permutation is uniform. Every original match between
retained labels is preserved. Thus a meeting in the original prefixes
implies a meeting by that day in the reduced pair. Averaging over the
independent prefix law and taking the infimum proves the assertion.
\end{proof}
These two couplings preserve independent private randomization as well as
uniform relative labels. They do not establish consecutive-size
monotonicity for the untruncated expected time.

\section{The four-location model}\label{sec:model}
This section sets up the exact finite formulation used in the four-location
analysis. After conditioning on distinct first locations, a pair of private
histories is evaluated by counting the relative permutations under which
no meeting has occurred. These counts produce the quadratic cost matrices
and the continuation states needed for the lower bounds, renewal
construction, and approximation theorem.

The players have no common labels for the four locations. They use the same
strategy with independent private randomization, can recognize and revisit
locations, and learn only whether their visits coincide. There is no
communication, marking, or meeting between visits. Every location can be
visited on the next day.

Condition on distinct first-day locations. Each player calls their initial
location $0$ and privately orders the other three locations uniformly. Time
$0$ is the first day; $T\geq1$ is the additional time to meeting. Write $R_4$
for the infimum of $\E T$ over all admissible symmetric strategies. The
meeting-day value is therefore
\begin{equation}\label{eq:convention}
 M_4=1+\frac34R_4.
\end{equation}
No restriction on memory or stationarity is imposed.

A \emph{canonical history} records visits by labels, introducing previously
unused labels in increasing order. Label $0$ is initially introduced;
after $k$ labels have been introduced, the next label belongs to
$\{0,\ldots,\min(3,k)\}$. For an integer $h\geq0$, let $\mathcal W_h$
be the set of canonical histories recording $h$ additional visits after
time $0$. Since the relative labeling is uniform, independent uniform
permutations of the three non-home labels preserve every pairwise meeting
probability. Applying them
after relabeling visits in order of first use makes the correspondence
between canonical labels and locations independent of the canonical
history. Thus the representation below loses no admissible value.
One can sample all private random choices along the hypothetical execution
in which no meeting occurs. A strategy is thus a probability law on infinite
canonical histories; the two players' hypothetical histories are independent
copies. The private uniform orderings are independent of these histories.
Conversely, every such law defines an admissible strategy. In particular,
conditioning an actual strategy on survival is not used to define its
private-history law.

Let $S_4$ be the set of permutations of $\{0,1,2,3\}$. The relative
permutation $\pi$ maps the second player's labels to the first player's
labels. Initially it is independent of the histories and uniform on
\begin{equation}\label{eq:perms}
 \PiFour=\{\pi\in S_4:\pi(0)\ne0\},\qquad |\PiFour|=18.
\end{equation}
For labels $a,b$, put $E_{ab}=\{\pi\in S_4:\pi(b)=a\}$.
For two histories define their surviving permutations by
\begin{equation}\label{eq:survive}
 S_0(u,v)=\PiFour,\qquad
 S_t(u,v)=S_{t-1}(u,v)\setminus E_{u_tv_t}.
\end{equation}
For $u,v\in\mathcal W_h$, the integer matrices
\begin{equation}\label{eq:AB}
 A_h(u,v)=\sum_{t=0}^{h-1}|S_t(u,v)|,
 \qquad B_h(u,v)=|S_h(u,v)|
\end{equation}
count elapsed survival and terminal survival. Both are symmetric, by
inverting the relative permutation. If $x$ is the common law on
$\mathcal W_h$, then
\begin{equation}\label{eq:truncated}
 \E\min(T,h)=\frac{x^\top A_hx}{18},\qquad
 \Prb(T>h)=\frac{x^\top B_hx}{18}.
\end{equation}

\paragraph{Common-history continuation states.}
If both hypothetical histories agree and have visited $j$ distinct labels,
including their initial labels, failure leaves the uniform prior
\begin{equation}\label{eq:Sk}
 U_j=\{\pi\in S_4:\pi(i)\ne i\text{ for }0\leq i<j\},
 \qquad m_j=|U_j|,
 \qquad (m_1,m_2,m_3,m_4)=(18,14,11,9).
\end{equation}
Let $\rho_j$ be the infimum of the expected additional meeting time when
the prior is uniform on $U_j$, labels $0,\ldots,j-1$ have already been
introduced, and the future private laws are independent and identical.
All these values concern four physical locations; $\rho_1=R_4$.
The timing of the fixed common past does not restrict the possible future
laws, so this definition applies after every such common history.
Independent uniform visits give $0\leq\rho_j\leq4$.

Starting in state $j$, canonical histories may initially use labels
$0,\ldots,j-1$ and introduce the remaining labels in increasing order.
Write $k(p)$ for the number of introduced labels after a word $p$.
The definitions of $S_t$ extend to this state by setting $S_0=U_j$.
For a common word $p$, its terminal surviving set is $U_{k(p)}$.

\section{Finite lower certificates}\label{sec:continuation}
We turn finite trees of private histories into lower bounds valid for every
infinite strategy. The argument combines elapsed costs with lower bounds on
future costs, allowing the evaluation to stop when the two private histories
share a prescribed prefix. A single affine lemma justifies a proposed lower
bound even when it reappears as a future-cost estimate in the same inequality,
without assuming that the infimum is attained.

Fix an initial state $j$. The auxiliary functions $D$ below are sums over
surviving permutations; we divide by $m_j$ when forming expected-cost
matrices.
A continuation charge $q_k$ means a proposed lower bound on the conditional
value $\rho_k$. Its contribution at a common history is consequently
$m_kq_k/m_j$. A charge is usable in a game inequality when
$0\leq q_k\leq\rho_k$.

\subsection{Terminal and prefix costs}
For $S\subseteq U_j$, allow a coordinator to see both private histories and
choose both subsequent visits, while the true relative permutation remains
unknown. Its minimum continuation cost summed over $S$ is
\begin{equation}\label{eq:DP}
 D(\varnothing)=0,\qquad
 D(S)=|S|+
 \min_{\substack{0\leq a,b\leq3\\S\cap E_{ab}\ne\varnothing}}
 D(S\setminus E_{ab})\quad(S\ne\varnothing).
\end{equation}
This is an acyclic recursion in $|S|$. Every surviving permutation incurs
one day before the next observation. A move removing no permutation can
be omitted, and a removing move exists whenever $S\ne\varnothing$.
Induction on $|S|$ proves that \eqref{eq:DP} is the exact coordinated
value, including against randomized policies. Its greater information and
control make it a lower bound for the private players.

If the second player's next visits are a prescribed word $w$, retain those
visits in the relaxation. Define
\begin{equation}\label{eq:tail}
 D_{\varnothing}(S)=D(S),\qquad
 D_{(b,w)}(S)=|S|+\min_{0\leq a\leq3}D_w(S\setminus E_{ab}).
\end{equation}
The analogous formula with the first player's suffix fixed is obtained by
inverting the permutations. Unlike \eqref{eq:DP}, the minimum in
\eqref{eq:tail} includes moves that remove no permutation: the prescribed
suffix still shortens.

A finite history tree is \emph{complete} if each infinite canonical history
has exactly one leaf as a prefix. Equivalently, no leaf is a proper prefix
of another and every internal vertex contains all legal next visits.
Its leaf set $\Lvs$ will always consist of nonempty words. For $u,v\in\Lvs$
let $a=\min(|u|,|v|)$. If $u\ne v$ and $|u|\leq|v|$, define the normalized
terminal cost
\begin{equation}\label{eq:fine-cost}
 F(u,v)=\frac1{m_j}\left(
 \sum_{t=0}^{a-1}|S_t(u,v)|+
 D_{(v_{a+1},\ldots,v_{|v|})}(S_a(u,v))\right).
\end{equation}
Use the symmetric formula if $|v|<|u|$. If $u=v$, retain the symmetric
continuation information instead:
\begin{equation}\label{eq:common-cost}
 F(u,u)=f_u,
 \qquad
 f_p=\frac1{m_j}\left(
 \sum_{t=0}^{|p|-1}|S_t(p,p)|+m_{k(p)}q_{k(p)}\right).
\end{equation}
The same formula defines $f_p$ at every nonempty internal prefix $p$.
These rules specify every matrix entry by finite permutation enumeration
and the recursions \eqref{eq:DP}--\eqref{eq:tail}.

\subsection{Averaging stopping inequalities}
Let $\mathcal I$ contain the nonempty proper prefixes of the leaves.
A \emph{prefix plan} is a vector $\beta=(\beta_p)_{p\in\mathcal I}$ with
\begin{equation}\label{eq:prefix-budget}
 \beta_p\geq0,\qquad
 \sum_{p\prec u}\beta_p\leq1\quad(u\in\Lvs),
\end{equation}
where $p\prec u$ means that $p$ is a proper prefix of $u$.
Define the normalized symmetric matrix
\begin{equation}\label{eq:prefix-mixture}
 C_\beta(u,v)=
 \left(1-\sum_{\substack{p\prec u\\p\prec v}}\beta_p\right)F(u,v)
 +\sum_{\substack{p\prec u\\p\prec v}}\beta_p f_p.
\end{equation}

\begin{proposition}[Prefix stopping inequality]\label{prop:prefix-cuts}
If all continuation charges are valid, every admissible symmetric
continuation of mean $V$, with hypothetical leaf law $x$, satisfies
\begin{equation}\label{eq:prefix-validity}
 V\geq x^\top C_\beta x.
\end{equation}
The vector $x$ is any probability vector arising from a private law;
no label-permutation invariance of $x$ is required.
\end{proposition}
\begin{proof}
Assign to prefix $p$ the half-open interval of length $\beta_p$ starting at
the sum of the coefficients of its proper ancestors. The path budgets place
all intervals in $[0,1]$, and comparable prefixes have disjoint intervals.
For a fixed number in $[0,1]$, the prefixes whose intervals contain it
therefore form an antichain: no selected prefix extends another.

If both private histories enter the same selected prefix $p$, apply its
continuation inequality before revealing either suffix. Conditioning two
independent private random seeds on the same specified prefix leaves
independent identical conditional suffix laws. Survival depends only on
the relative permutation and restricts it to $U_{k(p)}$; it does not
further condition these seeds. Thus $f_p$ bounds the normalized cost on
this whole common-prefix event. Such events are disjoint for distinct
selected prefixes. On all remaining leaf pairs use $F(u,v)$: the
coordinator is a relaxation for unequal leaves, and equal leaves again
leave independent identical suffix laws.

Average these valid inequalities over an independent uniform number in
$[0,1]$. Each prefix is selected with probability $\beta_p$, and a leaf
pair has at most one selected common prefix. The resulting coefficients
are exactly \eqref{eq:prefix-mixture}. Averaging over the product leaf law
proves \eqref{eq:prefix-validity}. The auxiliary uniform number averages
inequalities; it is not shared randomization available to the players.
\end{proof}

The prefix inequality is applied to an entire common-prefix event. It is
not applied after conditioning on two different specified descendant
leaves; their conditional suffix laws need not be identical.

\subsection{Closing a formal charge without circularity}
Let $J$ denote the all-ones matrix of the relevant size. A
\emph{Gram certificate at level $\ell$} is a decomposition
\begin{equation}\label{eq:Gram-certificate}
 C-\ell J=G+N,\qquad G\succeq0,\qquad N\geq0\quad\text{entrywise}.
\end{equation}
Here $G\succeq0$ means positive semidefinite. For every probability
vector $x$, this decomposition gives $x^\top Cx\geq\ell$.

\begin{lemma}[Formal-charge closure]\label{lem:formal-charge-closure}
Fix valid nonnegative charges $q_k$ for $k>j$, and let $C_\beta(s)$ be
\eqref{eq:prefix-mixture} with the initial-state charge $q_j$ replaced by
a formal parameter $s$. If $s>0$, $\ell\geq s$, and
$C_\beta(s)$ has a Gram certificate at level $\ell$, then
$\rho_j\geq\ell$.
\end{lemma}
\begin{proof}
The matrix $C_\beta(s)$ is affine and entrywise nondecreasing in $s$.
Every leaf and every permitted stopping prefix is nonempty, so each of its
costs at $s=0$ includes the first day, incurred by all $m_j$ initial
permutations. All other terms are nonnegative. The entrywise convex
combination \eqref{eq:prefix-mixture} therefore satisfies
$C_\beta(0)\geq J$.

Put $R=\rho_j$, which is finite. Proposition~\ref{prop:prefix-cuts} is
valid at the \emph{true} charge $R$. If $R<s$, every admissible
continuation of finite mean $V$ and leaf law $x$ would satisfy
\begin{align*}
 V&\geq x^\top C_\beta(R)x\\
  &=\left(1-\frac Rs\right)x^\top C_\beta(0)x
       +\frac Rs x^\top C_\beta(s)x\\
  &\geq1-\frac Rs+\ell\frac Rs
   =R+\left(1-\frac Rs\right)+\frac{R(\ell-s)}s>R.
\end{align*}
The positive gap is independent of the strategy, contradicting the
definition of the infimum $R$. Hence $R\geq s$. Monotonicity then gives
$V\geq x^\top C_\beta(R)x\geq x^\top C_\beta(s)x\geq\ell$ for every
strategy, so $R\geq\ell$. Infinite means satisfy these finite bounds
automatically. Attainment of the infimum is not needed.
\end{proof}

\section{The four-location lower endpoint}\label{sec:lowercert}

We apply the general certificate construction first to the continuation states
and then to the original four-location game. Exact matrix decompositions
certify the required continuation bounds and the final rational lower
endpoint. Every state considered here still has four physical locations;
the states differ only in the information retained after a common private
history.

\subsection{Posterior charges}
\begin{theorem}\label{thm:posterior-bounds}
The unrestricted continuation values satisfy
\begin{equation}\label{eq:posterior-bounds}
 \rho_2\geq\frac{13}{4},\qquad
 \rho_3\geq\frac{2013}{625},\qquad
 \rho_4\geq\frac{3251}{1000}.
\end{equation}
\end{theorem}
\begin{proof}
The ancillary data specify complete trees, feasible rational prefix plans,
and rational factors for the following three instances. All charges in
the table are conditional expected times.
\begin{center}
\begin{tabular}{crcll}
\toprule
Initial state & Leaves & Leaf depths & Formal charge $s$
 & Other continuation charges\\
\midrule
$4$ & 16,528 & $7,8$ & $3251/1000$ & none\\
$3$ & 5,086 & $6,7$ & $2013/625$ & $q_4=3251/1000$\\
$2$ & 2,460 & $6,7$ & $13/4$
 & $q_3=32181/10000$, $q_4=3251/1000$\\
\bottomrule
\end{tabular}
\end{center}
Exact reconstruction by \eqref{eq:DP}--\eqref{eq:prefix-mixture} verifies
\begin{equation}\label{eq:posterior-SPN}
 C_\beta(s)-sJ=G+N,\qquad G\succeq0,\qquad N\geq0
 \quad\text{entrywise}
\end{equation}
in each instance. The stored raw cost and Gram matrices are divided by
$m_j$ to obtain this normalization.

For completeness, positivity of the compressed rational factors is purely
algebraic. Their expanded blocks are positive multiples of $VV^\top$ or,
for $d=2,3$, of
\begin{equation}\label{eq:factor-positivity}
 \sum_{a=1}^dV_aV_a^\top
 -\frac1{d+1}\left(\sum_{a=1}^dV_a\right)
                  \left(\sum_{a=1}^dV_a\right)^\top
 =\frac{\displaystyle\sum_aV_aV_a^\top+
          \sum_{a<b}(V_a-V_b)(V_a-V_b)^\top}{d+1}\succeq0.
\end{equation}
All $V_a$ are integer matrices obtained from the stored factors by the
specified finite permutation actions; their common factor scales are
positive integers. Thus no numerical eigenvalue test is involved.
The ancillary specification and reconstruction checks are given in
Appendix~\ref{app:verification}.

Apply Lemma~\ref{lem:formal-charge-closure} first in state $4$, then in
state $3$, and finally in state $2$. The state-$2$ charge is valid because
$32181/10000<2013/625$. This proves all three bounds.
\end{proof}

\subsection{The global lower endpoint}
The global tree has 6,298 leaves, of depths six through twelve, and 2,145
nonempty proper prefixes. Its charges besides the formal self-charge are
\begin{equation}\label{eq:global-charges}
 q_2=\frac{13}{4},\qquad q_3=\frac{161}{50},\qquad
 q_4=\frac{3251}{1000}.
\end{equation}
They are valid by Theorem~\ref{thm:posterior-bounds}. The prefix coefficients
are nonnegative multiples of $10^{-10}$ and satisfy
\[
 \max_{u\in\Lvs}\sum_{p\prec u}\beta_p
 =\frac{9720206251}{10^{10}}<1.
\]
The supplied integer matrix $Z$ has 6,298 rows and columns and defines
\[
 G=\frac{ZZ^\top}{(20{,}000{,}000)^2}\succeq0.
\]
Set
\begin{equation}\label{eq:global-formal-surplus}
 s=\frac{30240239}{9000000},\qquad
 \epsilon=\frac{627663227}{3600000000000000},\qquad
 H=C_\beta(s)-G-sJ.
\end{equation}
For distinct leaves put $d_{uv}=\max\{\epsilon-H_{uv},0\}$.
Exact reconstruction checks every matrix entry and the inequalities
\begin{equation}\label{eq:row-hinge}
 H_{uu}-\epsilon\geq\sum_{v\ne u}d_{uv}
 \qquad(u\in\Lvs).
\end{equation}
Define, using the coordinate vectors $e_u$,
\begin{equation}\label{eq:Laplacian-correction}
 L=\sum_{u<v}d_{uv}(e_u-e_v)(e_u-e_v)^\top\succeq0.
\end{equation}
Its off-diagonal entries are $-d_{uv}$ and its diagonal entries are
$\sum_{v\ne u}d_{uv}$. The definition of $d_{uv}$ and
\eqref{eq:row-hinge} therefore give
\begin{equation}\label{eq:global-SPN}
 C_\beta(s)-(s+\epsilon)J=(G+L)+N,
 \qquad N\geq0\quad\text{entrywise}.
\end{equation}
This is a Gram certificate at level $s+\epsilon$. Lemma~\ref{lem:formal-charge-closure}
gives
\begin{equation}\label{eq:conditional-lower-final}
 R_4\geq s+\epsilon
 =\frac{12096096227663227}{3600000000000000}.
\end{equation}
Converting by \eqref{eq:convention} proves
\begin{equation}\label{eq:lowerfinal}
 M_4\geq\frac{16896096227663227}{4800000000000000}
 >3.520020047429838958.
\end{equation}
The tree is complete, so this certificate bounds every admissible private
law, including those with unbounded memory and nonperiodic continuations.

\section{Refining a finite certificate}\label{sec:refinement-duality}
Replacing leaves by complete finite subtrees preserves every existing
certificate level, provided the continuation estimates stay fixed and all
nonempty proper prefixes remain available for stopping. The proof assigns
unused stopping weight to former leaves and lifts the positive semidefinite
matrix through the map from new leaves to their old ancestors.

\begin{theorem}[Complete refinement]\label{thm:complete-refinement}
Replace any leaves of a finite complete tree by complete finite subtrees.
Allow every nonempty proper prefix of the refined tree, and keep all
continuation charges fixed. Every Gram certificate on the old tree lifts
to a certificate at the same level on the refined tree.
\end{theorem}
\begin{proof}
Let $P$ have one row for each old leaf and one column for each new leaf,
with a $1$ precisely when the old leaf is a prefix of the new one. Then
$P^\top\mathbf1=\mathbf1$. Keep every old proper-prefix coefficient. At an old
leaf $u$ that becomes internal put
\[
 \beta'_u=1-\sum_{p\prec u}\beta_p,
\]
and set all deeper new coefficients to zero. These coefficients are
nonnegative and satisfy every new path budget.

Two new leaves below the same old leaf now have exactly the old mixed
diagonal cost: the new coefficient stops all remaining mass at that old
leaf. New leaves with different old ancestors retain the same common
prefix coefficients. Their additional prescribed moves restrict the
coordinator's choices, so their fine cost cannot decrease; its coefficient
in \eqref{eq:prefix-mixture} is nonnegative. Consequently
\[
 C'_{\beta'}-\ell J\geq
 P^\top(C_\beta-\ell J)P\quad\text{entrywise}.
\]
If the old certificate is $C_\beta-\ell J=G+N$, take
$G'=P^\top GP\succeq0$. The remaining matrix is entrywise nonnegative,
as required.
\end{proof}
The theorem establishes preservation under refinement. It makes no claim
of strict improvement or convergence of this particular Gram-certificate
family to the unrestricted game value.

\section{The four-location upper endpoint}\label{sec:upper}\label{sec:uppercert}
For the upper bound we use a renewal strategy: after a failed block, each
player repeats the same finite experiment with fresh private randomization.
The exact counts of elapsed survival and terminal survival determine its
expected meeting time through a single fractional quadratic expression.
We evaluate the supplied rational law and prove that it improves every
member of the correlated-tour family defined in
Section~\ref{subsec:comparison}.

Fix a positive integer block length $h$ and a probability vector $x$ on canonical histories
of length $h$. At each block, each player samples a history from $x$ and
uses a fresh independent uniform ordering of the three non-home locations.
Their respective first-day locations remain their homes. If the block
fails, repeat with fresh randomization. Conditional on distinct homes, the
block distribution is the same after every previous failure, irrespective
of those homes' physical identities. Thus \eqref{eq:truncated} gives the
renewal equation
\[
 R(x)=\frac{x^\top A_hx}{18}
      +\frac{x^\top B_hx}{18}R(x).
\]
If $x^\top B_hx<18$, its conditional mean is finite and equals
\begin{equation}\label{eq:renewal}
 R(x)=\frac{x^\top A_hx}{18-x^\top B_hx}.
\end{equation}
If $x^\top B_hx=18$, every block fails almost surely and $R(x)=\infty$.

The certificate \path{anc/upper.npz} supplies $h=18$, 1,191 distinct
canonical histories and positive integer weights $w$ summing to $q=10^7$.
Take $x=w/q$. Enumeration of the 18 relative permutations gives
\begin{equation}\label{eq:uppercounts}
 w^\top A_{18}w=6141340291831398,\qquad
 w^\top B_{18}w=2273313654488.
\end{equation}
The integer renewal denominator is
$18q^2-w^\top B_{18}w=1797726686345512>0$. Consequently
\begin{equation}\label{eq:upperfinal}
 M_4\leq1+\frac34
   \frac{6141340291831398}{1797726686345512}
 =\frac{12807463810438121}{3595453372691024}.
\end{equation}
Together with \eqref{eq:lowerfinal}, this proves Theorem~\ref{thm:main}.
The history law is specified directly; its verification requires neither
the numerical search that produced it nor an optimality claim about its
support. Arbitrary canonical sequences are allowed inside a block.

\subsection{Comparison with the first-same-or-different family}
\label{subsec:comparison}
The first-same-or-different (FSD) strategy of \cite{CFK2026} uses
three-day waiting or touring rounds, with waiting probability $p\in[0,1)$.
In each group of three rounds, the first two tour orders are independent
and uniform. If all three rounds are tours, the third tour is uniform
subject to its first location being the same as the preceding two first
locations when those agree, and distinct from both when they differ.
Otherwise its tour order is independent and uniform.

Here is a direct finite calculation of its value. One Anderson--Weber
round has mean cost and survival probability
\[
 a(p)=\frac{43-14p+25p^2}{18},\qquad
 b(p)=\frac{3p^2-2p+1}{2}.
\]
A three-round block therefore has cost $a(1+b+b^2)$ and survival $b^3$.
The FSD rule leaves its survival unchanged and decreases its cost by
$(1-p)^6/81$. These counts can be checked by the same eighteen-permutation
formula \eqref{eq:AB}, which applies verbatim to fixed-label words even
when they are not canonical: there are $7^3=343$ words of three rounds, where
one round is a wait or one of six tours. Assign a word with $r$ waits
coefficient $6^r/216$ in its probability
$p^r(1-p)^{3-r}$. FSD changes only the 216 all-tour words: 72 are allowed,
each with coefficient $3/216$. Grouping the difference of the two quadratic
costs by the total number of waiting rounds in the pair gives $1/81$
for zero waits and zero for each of the other six possibilities; every
terminal-survival difference is zero. This is a finite rational
calculation, also reproduced by \path{verify_fsd_comparison.py}.
The renewal formula consequently gives
\[
 R_{\rm FSD}(p)=R_{\rm AW}(p)-g(p),\qquad
 R_{\rm AW}(p)=\frac{43-14p+25p^2}{9(1+2p-3p^2)},\qquad
 g(p)=\frac{8(1-p)^6}{81\{8-(3p^2-2p+1)^3\}}.
\]
Here all times are conditional on distinct initial locations.  We show
$R_{\rm FSD}(p)>171/50$ for every $p<1$, so this entire family has expected
meeting day greater than $3.565$.

Put $z=3p^2-2p+1\ge2/3$.  Factoring $8-z^3$ gives
\[
 g(p)=\frac{8(1-p)^5}{81(3p+1)(z^2+2z+4)}
 \le\frac{2(1-p)^5}{117(3p+1)}.
\]
For $p\ge1/4$, this is at most $27/11648<1/400$.  Also
\[
 R_{\rm AW}(p)-\frac{89}{26}
 =\frac{3053p^2-1966p+317}{234(1+2p-3p^2)}>0,
\]
since the numerator has positive leading coefficient and discriminant
$-6048$.  Thus
$R_{\rm FSD}(p)>89/26-1/400=171/50+3/5200$.
For $0\le p\le1/4$, instead use
\[
 R_{\rm AW}(p)-\frac{73}{21}
 =\frac{6(1-4p)(41-104p)}{189(1+2p-3p^2)}\ge0,
 \qquad g(p)\le\frac2{117}.
\]
Consequently
$R_{\rm FSD}(p)\ge73/21-2/117=171/50+1601/40950>171/50$.
At $p=1$ the conditional meeting time is infinite.  The certified renewal
law therefore improves every member of this family, including its
optimally chosen waiting probability.

\section{Finite approximation of the unrestricted value}\label{sec:convergence}
We relate finite optimization problems to the unrestricted four-location
value through two explicit error bounds. The first controls the loss from
truncating time; the second controls a finite convex relaxation of the
resulting quadratic problem. Letting the horizon and relaxation order grow
at suitable rates gives convergence, independently of the stronger
continuation estimates used in the numerical lower certificate.

For the canonical histories $\mathcal W_h$ of length $h$, let $A_h$ and $B_h$ be the
surviving-permutation matrices in \eqref{eq:AB}, and put
\[
 C_h=\frac{A_h+B_h}{18},\qquad
 L_h=\min_{x\in\Delta(\mathcal W_h)}x^{\mathsf T}C_hx,
 \qquad
 \Delta(I)=\{x\in\R_+^I:\one^{\mathsf T}x=1\}.
\]
The tail-sum identity gives
$x^{\mathsf T}C_hx=\E\min(T,h+1)$ for the private prefix law $x$.
Every such law extends to an admissible infinite strategy.

\begin{theorem}[Horizon approximation]\label{thm:horizon}
Let $R_0<\infty$ be the conditional expected time of a fixed feasible strategy.
Then $L_h$ is nondecreasing in $h$, and
\begin{equation}\label{eq:horizon}
 0\le R_4-L_h
 \le\frac{(R_0-1)L_h}{h+1}
 \le\frac{(R_0-1)R_0}{h+1}.
\end{equation}
In particular, $L_h\to R_4$.
\end{theorem}
\begin{proof}
Truncation proves $L_h\le R_4$ and monotonicity.  A minimizer $x$ exists on
the finite simplex.  Put $a=x^{\mathsf T}A_hx/18$ and
$b=x^{\mathsf T}B_hx/18$, so $L_h=a+b$ and $a\ge hb$.
Follow this prefix law and, if no meeting has occurred after $h$ additional
visits, restart the fixed strategy from the current locations.  Each player
calls its current location $0$, assigns the other locations fresh independent
uniform labels, and discards its past.  The current locations are distinct;
conditional on any such pair, the fresh private labels give the original
uniform relative-label prior.  The restarted cost is therefore $R_0$,
irrespective of the preceding private histories.  This admissible strategy
has cost $a+bR_0$, whence
\[
 R_4\le L_h+(R_0-1)b
       \le L_h+\frac{(R_0-1)L_h}{h+1}.
\]
Finally $L_h\le R_4\le R_0$.
\end{proof}

For completeness, a finite convex hierarchy also approximates each quadratic
minimum. For a nonempty finite index set $I$ and integer $m\ge2$, define
\begin{equation}\label{eq:Yalpha}
 Y_\alpha=\frac{\alpha\alpha^{\mathsf T}-\diag(\alpha)}{m(m-1)},
 \qquad
 \mathcal E_m(I)=\operatorname{conv}
 \{Y_\alpha:\alpha\in\mathbb Z_+^I,\ \one^{\mathsf T}\alpha=m\}.
\end{equation}
Here $\operatorname{conv}$ denotes convex hull and $\diag(\alpha)$ has
diagonal $\alpha$.  The matrix $Y_\alpha$ is the joint law of two distinct
positions sampled from $m$ observations with counts $\alpha$.
Thus $\mathcal E_m(I)$ consists of pair laws of exchangeable $m$-tuples,
where exchangeability means invariance under permutation of the positions.
Independent sampling gives $xx^{\mathsf T}\in\mathcal E_m(I)$, and deleting
one uniformly selected observation gives
$\mathcal E_{m+1}(I)\subseteq\mathcal E_m(I)$.
For a symmetric matrix $C$ on $I$, set
\begin{equation}\label{eq:hierarchy}
 \ell_m(C)=\min\{\langle C,Y\rangle:
           Y\in\mathcal E_m(I),\ Y\succeq0\},
 \qquad \langle C,Y\rangle=\sum_{u,v\in I}C_{uv}Y_{uv}.
\end{equation}
At $m=2$ this is the doubly nonnegative relaxation: $Y$ is both positive
semidefinite and entrywise nonnegative, with entries summing to one.
This is the standard simplex coefficient hierarchy associated with
P\'olya's positivity theorem \cite{dKLP2006}, strengthened by the positive
semidefinite constraint.

\begin{theorem}[Convex approximation]\label{thm:hierarchy}
If $L=\min_{x\in\Delta(I)}x^{\mathsf T}Cx$ and
$D_{\max}=\max_{u\in I}C_{uu}$, then
\begin{equation}\label{eq:merror}
 0\le L-\ell_m(C)\le\frac{D_{\max}-L}{m-1}.
\end{equation}
The values $\ell_m(C_h)$ are nondecreasing in both $m$ and $h$, and
\begin{equation}\label{eq:combined}
 0\le R_4-\ell_m(C_h)
 \le\frac{(R_0-1)R_0}{h+1}+\frac{h+1}{m-1}.
\end{equation}
\end{theorem}
\begin{proof}
Writing $p=\alpha/m$, we have
\[
 \langle C,Y_\alpha\rangle
 =\frac{mp^{\mathsf T}Cp-\sum_u p_uC_{uu}}{m-1}
 \ge\frac{mL-D_{\max}}{m-1}.
\]
The inequality persists under convex combinations.  Since
$xx^{\mathsf T}$ is feasible for every probability vector $x$, it proves
\eqref{eq:merror}.  Nesting gives monotonicity in $m$.
For monotonicity in $h$, let $P$ aggregate length-$(h+1)$ histories by their
length-$h$ prefixes.  Aggregation preserves positive semidefiniteness and
maps $Y_\alpha$ to $Y_{P\alpha}$, hence preserves the count hierarchy.
Also
\[
 C_{h+1}=P^{\mathsf T}C_hP+\frac{B_{h+1}}{18}
         \ge P^{\mathsf T}C_hP
 \quad\hbox{entrywise}.
\]
Every feasible $Y$ is entrywise nonnegative, so aggregation cannot increase
the minimized objective.  Finally $(C_h)_{uu}\le h+1$; combine
\eqref{eq:merror} with Theorem~\ref{thm:horizon}.
\end{proof}
Taking $h$ of order $\varepsilon^{-1}$ and $m$ of order
$\varepsilon^{-2}$ therefore suffices for additive error $\varepsilon$,
using exact optimization at those levels.  Their dimensions can grow
rapidly.  This is a convergence statement, with no polynomial-time claim
and no assertion that the fixed level $m=2$ converges to $R_4$.

\section{Open questions}\label{sec:open-questions}
The main unresolved quantities are the exact four-location value and the
optimal asymptotic coefficient, including existence of the limit of $M_n/n$.
The complete-block theorem identifies a restriction that loses a positive
fraction of $n$; the partial-tour construction shows how distinct coverage
can avoid that restriction. On four locations, complete refinement preserves
existing certificates, whereas convergence is established only after also
strengthening the finite convex hierarchy. Whether a fixed semidefinite
level suffices is not decided here. Consecutive-size monotonicity of the
untruncated expected time also remains open.
\appendix
\section{Certificate data and verification}\label{app:verification}
This appendix connects each numerical theorem to its defining data and
acceptance inequalities. It describes how to reconstruct the finite strategy
costs and lower-certificate matrices, and how rational arithmetic or rigorous
numerical enclosures verify them. It also distinguishes the recorded compact
verification from the separate reconstruction of the large pair recurrence
used in the asymptotic lower bound. Acceptance depends on the displayed
inequalities, independently of the numerical search that produced the data;
decimal bounds are rounded outwards from their defining exact quantities.

\paragraph{Data specifying the witnesses.}
Download and extract the reproducibility archive \cite{DuVerification}.
Its directory \path{anc/proof/} contains the verification drivers,
manifests and fixed arrays. Run the compact replay from that directory with
\begin{verbatim}
python3 verify_submission.py --jobs 3
python3 verify_simplifications.py
\end{verbatim}
The first command writes to a fresh run directory and preserves the supplied
reference receipts. The second checks the additional assumptions and
identities used in the simplified proofs. Data paths in the following list
are relative to the bundle's \path{anc/} directory.
The nine-schedule law is given
in the paper; \path{verify_counterexample.py} independently reconstructs its
81 ordered pair costs and rational comparison.  The other endpoint data are:
\begin{itemize}\small\raggedright
\item \path{asym_upper/best_law.json}: the 223 prefix words, their positive
integer masses, the continuation coin numerators and their common
denominator, and the waiting-location choices at every continuation node.
\item \path{asym_lower/}: the complete lower-certificate data specified
in Table~\ref{tab:asymptotic-lower-data}.
\item \path{k4_global/certificates/d9_tree3251_certificate.npz} and
\path{k4_global/certificates/state2_tree325_certificate.npz}: the state-$4$
and state-$2$ trees, prefix plans, charges and integer factors.
\item \path{k4_continuation/v21_acceptance/state3_32208_certificate.npz}:
the state-$3$ witness at $2013/625$, in the same mathematical format.
\item \path{k4_global/v17/final_Laplacian_certificate.npz}: the global
prefix numerators, charges and exact surplus; the accompanying
\path{certificates/global_certificate.npz} within \path{k4_global/}
supplies its leaf order and integer Gram factor.
\item \path{upper.npz}, also supplied as \path{upper.csv}: the arrays
\texttt{words} and \texttt{weights} specifying the four-location renewal law.
\end{itemize}
The archive manifest identifies the fixed input bytes.  A replay computes
new results; a stored verification receipt is not a replacement for checking
the certificate inequalities.  The archive README gives the commands and
software requirements, including the separate reconstruction of the compiled C++ pair recurrence
below.

\paragraph{Asymptotic lower data.}

The arrays are in \path{anc/asym_lower/}. Table~\ref{tab:asymptotic-lower-data}
identifies their roles in the displayed formulas. They form part of the
computer-assisted certificate; \texttt{MANIFEST.json} fixes their SHA-256 values.

\begin{table}[!t]
\centering\small
\caption{Data for the asymptotic lower certificate. Paths in this table
are relative to \texttt{anc/asym\_lower/}.}\label{tab:asymptotic-lower-data}
\begin{tabular}{>{\raggedright\arraybackslash}p{.43\textwidth}>{\raggedright\arraybackslash}p{.49\textwidth}}\toprule
Data&Meaning\\\midrule
\path{handover/recovered/Mozart_081_Joint_Shift_Certificate.zip},
\path{reoptimized_shift.npz}&The $144$ integer factors $R$ and rational
translations $\rho$; exact spline, exponential, Bernstein and integer
edge constructors for \eqref{eq:pair-bellman}.\\
\path{handover/recovered/reoptimized_terminal_types256.npz}&The full
terminal projection before widening to the four original-type offsets.\\
\path{handover/recovered/checkpoint_path_directions_N256.npz},
\path{checkpoint_path_gram_N256.npz},
\path{irregular_tail_partitions_N256.npz}&The first directions,
six-unit auxiliary certificate, and its complete duration partitions
and convex weights.\\
\path{handover/recovered/terminal_gram_frame.npz},
\path{distinct_visit_amplitudes.npz}&The reserved terminal frame and
the $1449$ continuation classes with their row-budget amplitudes.\\
\path{improve4/lower_opt/occupation_certificate.json},
\path{handover/recovered/joint_repeat_ordinates.npz}&The $64$ bands,
slopes, constants and shares, and the minima verifying
\eqref{eq:band-state-check}.\\
\path{improve10/rolling/rolling10_certificate.json}&The second direction
arrays, remembered checkpoints, exact single-history error, and center
correction; its referenced files contain the integer arrays.\\
\path{improve11/retrain/refit_certificate.json},
\path{refit_repeat_certificate.json}&The final factors, interval
outer products, $13$ separators, volume coefficients, cutoff and
rational simplex witness.\\\bottomrule
\end{tabular}
\end{table}

Paths without a repeated directory in the table have the directory
of the preceding file in their row.  The stored terminal refit subtracts
$81152299934655911/10^{17}$ from $H$; its stored constant is increased
by that same rational to obtain $\gamma$ in
\eqref{eq:final-terminal-comparison}.  This is only a matrix convention.

\paragraph{Four-location reconstruction.}
For each prior $U_j$, enumerate its permutations and the sixteen meeting
masks $E_{ab}$.  Represent a surviving set by its membership bits.  Each
visit adds its cardinality and removes the appropriate meeting mask.
Memoized evaluation of \eqref{eq:DP} and \eqref{eq:tail} therefore reconstructs
the physical costs exactly, including both orientations when leaf depths
differ.  Terminal charges are inserted only at equal histories and common
prefixes, as in \eqref{eq:common-cost}.

In a posterior packet, \texttt{tree\_words} stores the leaves, with negative
padding after each word; \texttt{prefixes}, \texttt{depth} and
\texttt{beta\_numerators} store its prefix-orbit representatives and weights, divided by
\texttt{coefficient\_denominator}.  The arrays \texttt{factor0},
\texttt{factor1}, and the further numbered factors where present are integer
Gram factors divided by \texttt{factor\_scale}.  Simultaneous permutations
of the $j$ introduced labels act on words and fix unused labels.  The
specified integer expansion under this action reconstructs the full Gram
matrix; its rational metrics have the algebraic positive semidefinite decompositions in
\eqref{eq:factor-positivity}.  The verifier checks the action, orbit coverage,
tree completeness, and every root-to-leaf prefix budget.  It then checks
every representative entry of \eqref{eq:posterior-SPN}.  The state-$3$
packet has 881 representative rows; its 4,480,766 checked entries cover all
25,867,396 full ordered entries by the verified action.  Its minimum raw
remainder is $188789503/12000000000000>0$.

For the global packet, all 39,664,804 ordered entries of $C_\beta(s)$ and
all 6,298 inequalities \eqref{eq:row-hinge} are checked.  The positive semidefinite proof is
the integer Gram factor together with the nonnegative-edge decomposition
\eqref{eq:Laplacian-correction}.  The maximum squared integer row norm is
$3832436140989175<2^{53}$.  Cauchy--Schwarz therefore bounds every sum of
absolute integer products by $2^{53}$, so the accelerated binary64 Gram
products are exact integer operations.  Subsequent integer comparisons
have explicit overflow bounds and use arbitrary-precision integers where
needed.  Independent direct integer row products provide additional checks.
The separate global audit checks all norms, diagonals, tree conditions and
selected entries; it is not a second full matrix sweep.  Independent
posterior audits check the full representative domain with exact coverage.

For the renewal upper bound, enumerate the same eighteen permutations for
all pairs of supported words.  Their survival sums give $A_{18}$ and
$B_{18}$, and the two integer quadratic sums in \eqref{eq:uppercounts}
give the exact quotient.  No property of a numerical optimizer is used.

\paragraph{Asymptotic evaluation and replay scope.}
The upper-bound verifier evaluates the candidate sets and rank moments and
independently evaluates first-hit distributions with the literal continuation
recursion.  Both calculations use rational arithmetic and outward exponential
enclosures.  They reproduce the interval in \eqref{eq:best-asym-upper}.

The compact lower-bound replay rebuilds the single-history recurrence and
its continuum allowance, all 591,361 terminal comparisons, the thirteen
sublevel separators, and the repeated-visit coefficients.  It uses supplied
pair-projection and occupation-band arrays as inputs.  Reconstructing
those arrays is a separate operation: from \path{anc/asym_lower/}, run
\begin{verbatim}
python3 verify.py --rebuild-native native_states.bin \
    --threads 4 --output lower_full_replayed.json
\end{verbatim}
The target state file must be new.  This command regenerates the rational
coefficients and guards, compiles the included C++17 recurrence, computes
all twenty-four stages, and compares the projected terminal matrix and
all sixty-four band arrays with the supplied inputs before running the
compact checks.  The supplied receipt covers the compact replay; a full pair-recurrence regeneration
is separately executable by this command. Its distinct scope is recorded
in the machine-readable verification result.

Two small supplementary checks accompany this manuscript.
\path{verify_fsd_comparison.py} independently enumerates the four-location
comparison and checks its quadratic proof.
\path{verify_volume_only.py} checks all thirteen final repeat coefficients
using only \eqref{eq:volume-repeat-coefficient}, then verifies the exact
final constant and simplex tangent. These checks certify the simplified
proof dependencies; they do not replace reconstruction of the underlying
occupation tables.


\begin{thebibliography}{99}
\bibitem{Alpern1995} S. Alpern. The rendezvous search problem. \emph{SIAM Journal on Control and Optimization}, 33(3):673--683, 1995. \href{https://doi.org/10.1137/S0363012993249195}{doi:10.1137/S0363012993249195}.
\bibitem{Alpern2002} S. Alpern. Rendezvous search: A personal perspective. \emph{Operations Research}, 50(5):772--795, 2002. \href{https://doi.org/10.1287/opre.50.5.772.363}{doi:10.1287/opre.50.5.772.363}.
\bibitem{Alpern2013} S. Alpern. Ten open problems in rendezvous search. In S. Alpern, R. Fokkink, L. G\k{a}sieniec, R. Lindelauf, and V. S. Subrahmanian (eds.), \emph{Search Theory: A Game Theoretic Perspective}, chapter 14, Springer, 2013. \href{https://doi.org/10.1007/978-1-4614-6825-7_14}{doi:10.1007/978-1-4614-6825-7\_14}.
\bibitem{AW1990} E. J. Anderson and R. R. Weber. The rendezvous problem on discrete locations. \emph{Journal of Applied Probability}, 27(4):839--851, 1990. \href{https://doi.org/10.2307/3214827}{doi:10.2307/3214827}.
\bibitem{Bonamy2023} M. Bonamy, M. Pilipczuk, J.-S. Sereni, and R. Weber. On the effect of symmetry requirement for rendezvous on the complete graph. \emph{Mathematics of Operations Research}, 48(2):942--953, 2023. \href{https://doi.org/10.1287/moor.2022.1288}{doi:10.1287/moor.2022.1288}.
\bibitem{CFK2026} J. Cembrano, F. Fischer, and M. Klimm. Faster symmetric rendezvous on four or more locations. \emph{arXiv:2604.02058v3}, 2026. \href{https://arxiv.org/abs/2604.02058v3}{arXiv:2604.02058v3}.
\bibitem{Dani2016} V. Dani, T. P. Hayes, C. Moore, and A. Russell. Codes, lower bounds, and phase transitions in the symmetric rendezvous problem. \emph{Random Structures \& Algorithms}, 49(4):742--765, 2016. \href{https://doi.org/10.1002/rsa.20691}{doi:10.1002/rsa.20691}. The numbering of its results cited here follows the open manuscript \href{https://arxiv.org/abs/1609.01582}{arXiv:1609.01582}.
\bibitem{dKLP2006} E. de Klerk, M. Laurent, and P. A. Parrilo. A PTAS for the minimization of polynomials of fixed degree over the simplex. \emph{Theoretical Computer Science}, 361(2--3):210--225, 2006. \href{https://doi.org/10.1016/j.tcs.2006.05.011}{doi:10.1016/j.tcs.2006.05.011}.
\bibitem{DuVerification} D. Du. \emph{Mozart Cafe verification archive}. Version 1.0.0, 2026. \href{https://github.com/Duke1968/mozart-cafe-verification/releases/tag/v1.0.0}{GitHub release v1.0.0}.
\bibitem{Fan2009} J. Fan. \emph{Symmetric Rendezvous Problem with Overlooking}. PhD thesis, University of Cambridge, 2009. \href{https://www.repository.cam.ac.uk/handle/1810/252151}{Repository record}.
\bibitem{Han2008} Q. Han, D. Du, J. Vera, and L. F. Zuluaga. Improved bounds for the symmetric rendezvous value on the line. \emph{Operations Research}, 56(3):772--782, 2008. \href{https://doi.org/10.1287/opre.1070.0439}{doi:10.1287/opre.1070.0439}.
\bibitem{Weber2009} R. Weber. The Anderson--Weber strategy is not optimal for symmetric rendezvous search on $K_4$. \emph{arXiv:0912.0670}, 2009. \href{https://arxiv.org/abs/0912.0670}{arXiv:0912.0670}.
\bibitem{Weber2012} R. Weber. Optimal symmetric rendezvous search on three locations. \emph{Mathematics of Operations Research}, 37(1):111--122, 2012. \href{https://doi.org/10.1287/moor.1110.0528}{doi:10.1287/moor.1110.0528}.
\end{thebibliography}
\end{document}